\documentclass[11pt,a4paper]{article}
\usepackage[margin=25mm]{geometry}
\usepackage[T1]{fontenc}
\usepackage{lmodern}
\usepackage{amsmath,amssymb,amsthm,mathtools,microtype}
\usepackage[Symbol]{upgreek}
\usepackage{enumitem}
\usepackage{calc}
\numberwithin{equation}{section}
\usepackage{xcolor} \usepackage[colorlinks=true,linkcolor=blue,citecolor=blue,urlcolor=blue]{hyperref}

\renewcommand{\preceq}{\preccurlyeq}

\renewcommand{\geq}{\geqslant}
\renewcommand{\leq}{\leqslant}
\renewcommand{\epsilon}{\varepsilon}
\hypersetup{pdftitle={A transexponential o-minimal structure --- Version 25}}
\newtheorem{theorem}{Theorem}[section]
\newtheorem{proposition}[theorem]{Proposition}
\newtheorem{lemma}[theorem]{Lemma}
\newtheorem{corollary}[theorem]{Corollary}
\newtheorem{fact}[theorem]{Fact}
\theoremstyle{definition}
\newtheorem{definition}[theorem]{Definition}
\theoremstyle{remark}
\newtheorem{remark}[theorem]{Remark}
\newtheorem{example}[theorem]{Example}

\DeclareMathOperator{\rank}{rank}
\DeclareMathOperator{\rk}{rk}
\DeclareMathOperator{\dcl}{dcl}

\newcommand{\R}{\mathbb R}
\newcommand{\C}{\mathbb C}
\renewcommand{\Re}{\operatorname{Re}}
\renewcommand{\Im}{\operatorname{Im}}
\DeclareMathOperator{\Log}{Log}
\DeclareSymbolFont{imag@m}{OT1}{cmr}{m}{ui}
\DeclareMathSymbol{\imag}{\mathord}{imag@m}{105}
\newcommand{\N}{\mathbb N}

\newcommand{\Q}{\mathbb Q}
\DeclareMathOperator{\an}{an}
\DeclareMathOperator{\reg}{reg}
\newcommand{\cA}{\mathcal A}
\newcommand{\cB}{\mathcal B}
\newcommand{\cC}{\mathcal C}
\newcommand{\cF}{\mathcal F}
\newcommand{\cG}{\mathcal G}
\newcommand{\cH}{\mathcal H}

\newcommand{\cO}{\mathcal O}
\newcommand{\cR}{\mathcal R}
\newcommand{\cS}{\mathcal S}
\newcommand{\cU}{\mathcal U}
\newcommand{\E}{\mathcal E}
\newcommand{\PP}{\mathsf P}

\newcommand{\sR}{{}^*\R}
\newcommand{\fm}{\mathfrak m}

\newcommand{\inv}{^{-1}}
\newcommand{\upo}{\upomega}
\title{A transexponential o-minimal structure}
\author{
Artem Chernikov \thanks{Department of Mathematics, University of Maryland, \texttt{artem@umd.edu}}
\and
Elliot Kaplan\thanks{Department of Mathematics, Stockholm University, \texttt{elliot.kaplan@math.su.se}}
\and
Adele Padgett \thanks{Kurt G\"odel Research Center, Universit\"at Wien, \texttt{adele.lee.padgett@univie.ac.at}}
}

\date{\today}
\begin{document}
\maketitle
\begin{abstract}
Let $c \leq 1$ and let $A$ be a real-analytic function with positive derivative satisfying the Abel equation $A(e^x-c) = A(x)+1$ for $x>0$.
We show that the expansion of the real field by all restricted analytic functions and the restriction $A|_{[1,\infty)}$ is o-minimal.
The compositional inverse of $A|_{[1,\infty)}$ eventually exceeds every fixed iterate of the exponential function.
\end{abstract}

\setcounter{tocdepth}{1}
\tableofcontents
\medskip
\section{Introduction}\label{sec:intro}

We fix a real number $c \leq 1$ and we set
\[
\E(x)\coloneqq e^x-c\quad(x\in\R),\qquad L(x)\coloneqq\log(x+c)\quad(x>-c).
\]
Then $\E$ is an increasing bijection $\R\to(-c,\infty)$ and $L$ is its compositional inverse.
As $\E(x)>x$ for all $x>0$, $\E$ maps the interval $(0,\infty)$ into itself.

We call a differentiable function $A\colon(0,\infty)\to\R$ satisfying
\begin{equation}\label{eq:abel}
A'(x)>0,\qquad A(\E(x))=A(x)+1
\quad(x>0)
\end{equation}
an \textbf{Abel function} for $\E$.
Though we only consider Abel functions on $(0,\infty)$, such a function can be extended to all of $\R$ when $c<1$.

Let $A$ be a real-analytic Abel function for $\E$ (we will see that such a function exists in Lemma~\ref{lem:existence}).
Then for each $n \in\N$, the Abel equation gives
\[
A(\E^{\circ n}(1))=A(1)+n,
\]
where $\E^{\circ n}$ denotes the $n$-fold composition of $\E$.
As $A$ is continuous and strictly increasing, it maps the interval $(0,\infty)$ to an open interval unbounded above.
Let $T\coloneqq A^{\operatorname{inv}}$ be the compositional inverse of $A$, so $T$ is an increasing real-analytic bijection from this interval onto $(0,\infty)$.
For every $x$ in the domain of $T$, substituting $T(x)>0$ into the Abel equation for $\E$ gives
\begin{equation}\label{eq:abelT}
\E(T(x)) = T(x+1).
\end{equation}
As we will see in Lemma~\ref{lem:transexp} below, this implies that $T$ is \textbf{transexponential}:\ it eventually exceeds each fixed iterate $\exp^{\circ k}$ of the exponential function.

Recall that an expansion $\cR$ of the real field is \textbf{o-minimal} if every $\cR$-definable set $X \subseteq \R$ is a finite union of points and intervals.
For us, definability in an expansion of the real field is always with real parameters, and a function (or restriction of a function) is definable when its graph is definable.
A function $f \colon [-1,1]^p\to \R$ is \textbf{restricted analytic} if $f$ is the restriction of a real-analytic function on an open neighborhood of $[-1,1]^p$.
Let $\R_{\an}$ be the expansion of the ordered real field by all restricted analytic functions (taken to be zero outside of this box).
Let $\R_{\an,\exp}$ be the further expansion of $\R_{\an}$ by the unrestricted real exponential function.
The structure $\R_{\an}$ is o-minimal~\cite{Gab68,vdD86}, and so is $\R_{\an,\exp}$~\cite{DriesMiller}.

\begin{theorem}\label{thm:main}
For every $c\leq1$ and every real-analytic Abel function $A$ for $\E$, the structure $\R_{\an,A}\coloneqq (\R_{\an},A|_{[1,\infty)})$ is o-minimal.
\end{theorem}

The restriction $T|_{[A(1),\infty)}$ is interdefinable with $A|_{[1,\infty)}$ in any structure on the reals; in particular, it is definable in $\R_{\an,A}$.

This result cannot be extended to two Abel functions at once:\ by Corollary~\ref{cor:not-ominimal} below, if real-analytic Abel functions for $e^x-b$ and $e^x-c$ are both definable on some half-line in a common o-minimal expansion of the real field, then $b=c$ and the two functions differ by a constant.

\begin{corollary}\label{cor:definable}\
\begin{enumerate}
\item\label{exp-definable} The exponential function is definable in $\R_{\an,A}$, thus $(\R_{\an,\exp},A|_{[1,\infty)})$ is also o-minimal.
\item\label{A-definable} If $c<1$, then the unique analytic extension of $A$ to $\R$ is definable in $\R_{\an,A}$.
\end{enumerate}
\end{corollary}
\begin{proof}
\eqref{exp-definable} follows immediately from Miller's dichotomy~\cite{Miller} and Lemma~\ref{lem:transexp}.
However, we can also give an explicit definition:\ if $x\geq1$, then $\E(x)$ is the unique $y\geq1$ satisfying $A(y)=A(x)+1$.
Thus, $\exp$ is definable on $[1,\infty)$, and thus on all of $\R$.

For~\eqref{A-definable}, suppose $c<1$.
As $\E(x)>x$ for all $x$, the sequence $\E^{\circ n}(-c)$ is increasing, and it is unbounded since a finite limit would be a fixed point of $\E$, so we find $n\geq1$ with $\E^{\circ (n-1)}(-c)\geq 1$.
Then for $x \in \R$, we have
\[
\E^{\circ n}(x) = \E^{\circ (n-1)}(\E(x)) >\E^{\circ (n-1)}(-c)\geq 1
\]
and we set $\widetilde{A}(x) \coloneqq A(\E^{\circ n}(x))- n$.
Then $\widetilde{A}$ is definable in $\R_{\an,A}$ by~\eqref{exp-definable}, it is real analytic on $\R$, satisfies~\eqref{eq:abel}, and agrees with $A$ on $(0,\infty)$.\end{proof}

\begin{remark}\label{rem:c-large}
Everything in this paper goes through for $c>1$, with a number of routine changes.
In this case, the equation $\E(x)=x$ has a unique positive solution $c_0$, and $\E$ restricts to an increasing bijection $(c_0,\infty)\to(c_0,\infty)$ with $\E(x)>x$ for $x>c_0$.
Abel functions are then defined on $(c_0,\infty)$, and Theorem~\ref{thm:main} becomes the o-minimality of $(\R_{\an},A|_{[c_0+1,\infty)})$.
\end{remark}

\subsection{Background and related work}\label{subsec:literature}

Wilkie proved that $\R_{\exp}$, the real field expanded by the real exponential function, is o-minimal~\cite{Wilkie1996}.
Miller then proved that every o-minimal expansion of the real field is polynomially bounded or defines the exponential function~\cite{Miller}.
Van den Dries and Miller introduced an analogous notion of exponentially bounded o-minimal structures, and remarked that they did not know whether there are o-minimal structures that are not exponentially bounded~\cite{DriesMillerGeometric}; see also the survey~\cite[Section~6]{DriesSurvey}.

In the following years, several new methods of producing o-minimal structures were found~\cite{DriesSpeisseggerMultisummable,Speissegger,LionMillerSpeissegger,RSW03,RS2015}, all of which, in the known cases, produce exponentially bounded structures.
Marker and Miller proposed that one might produce a transexponential o-minimal structure by expanding the real field by a real-analytic function $T$ satisfying $T(x+1) = e^{T(x)}$ whose germ at $+\infty$ belongs to a Hardy field~\cite{MarkerMillerLevels}.
Such a function exists:\ Kneser constructed a real-analytic solution $T$~\cite{Kneser} and Boshernitzan proved that the germ of any such solution belongs to a Hardy field~\cite{Boshernitzan1986}.
As Boshernitzan claims, minor modifications show that the germ of any increasing smooth solution of $T(x+1)=e^{T(x)}-1$ (or even of $T(x+1)=e^{T(x)}-c$) belongs to a Hardy field.
Recent work by Aschenbrenner, van den Dries, and van der Hoeven~\cite{ADHHardy,ADHMaximal2024} yields more general methods of extending Hardy fields, some of which we make use of here.
See also Szekeres for the existence of a real-analytic solution $T$ of $T(x+1) = e^{T(x)}-1$~\cite{Szekeres} and the work of Belitskii and Lyubich~\cite{BelitskiiLyubich} and Bonet and Doma\'nski~\cite{BonetDomanski} for general conditions on $\varphi$ guaranteeing the existence of a real-analytic $f$ with $f(\varphi(x)) = f(x)+1$.

By generalizing van den Dries, Macintyre, and Marker's construction of logarithmic-exponential transseries in~\cite{LEseries}, Padgett built a Hardy field that is closed under composition and contains a solution to~\eqref{eq:abel} with $c=0$ together with its compositional inverse~\cite[Theorem~1.2]{Padgett2022}.
O-minimality of the expansion of the real field generated by these functions would follow from a quantifier elimination result, as in~\cite{DMM}, though this is left open.
There is a substantial body of work on constructing fields of formal series containing Abel functions for exponentiation and its transfinite iterates.
Schmeling constructed such fields and studied derivation and composition operators on them~\cite{Schmeling2001}.
This work has been extended by van den Dries, van der Hoeven, and Kaplan~\cite{vdDvdHK2019}, by Bagayoko, van der Hoeven, and Kaplan~\cite{BvdHK2021}, and by Bagayoko and van der Hoeven~\cite{BvdH2023}.

Bagayoko, Kaplan, and Padgett, following a suggestion of Speissegger, attempted to use a criterion of Lion~\cite{Lion} that generalizes work of Wilkie~\cite{Wilkie} and Karpinski and Macintyre~\cite{KarpinskiMacintyre} to show that $\R_{\an,A}$ is o-minimal.
Recently, Fu used Wilkie's criterion~\cite[Theorem~1.9]{Wilkie} to show that the expansion of $\R_{\an,\exp}$ by an analytic transexponential function is o-minimal provided that certain systems of functions definable in this expansion have ``many'' regular values~\cite{Fu2026}.

Another possible method of constructing a transexponential o-minimal structure was identified by Miller and Speissegger~\cite[Corollary~2]{MillerSpeisseggerPfaffian}:\ if an o-minimal expansion of the real exponential field is not closed under asymptotic integration, then its Pfaffian closure is not exponentially bounded.
This was used in an unpublished note of Miller to show how an o-minimal expansion of the ordered group of \emph{rationals} with a pole (a definable map from a bounded set onto an unbounded set) yields a transexponential o-minimal expansion of the reals~\cite{Millernote}.
It is still open whether such an expansion of $(\Q,<,+)$ exists.

\subsection{Existence and transexponential growth}\label{subsec:existence}

\begin{lemma}\label{lem:existence}
There is a real-analytic Abel function for $\E$.
\end{lemma}
\begin{proof}
When $c = 1$, Szekeres constructs a real-analytic Abel function~\cite{Szekeres}; see Example~\ref{ex:szekeres} below.
Suppose $c<1$.
Then the map $\E \colon \R \to \R$ is real analytic with no critical points and no fixed points, so by Bonet and Doma\'nski~\cite[Theorem~4.2]{BonetDomanski}, there is a real-analytic function $A\colon \R\to \R$ with no critical points such that $A\circ \E = A+1$.
By continuity, $A'$ has constant sign; this sign is positive, since otherwise $\E(x)>x$ would imply $A(\E(x))<A(x)$.
Thus the restriction of $A$ to $(0,\infty)$ is a real-analytic Abel function for $\E$.
\end{proof}

\begin{example}\label{ex:kneser}
For $c=0$, Kneser's construction~\cite{Kneser} gives a real-analytic Abel function $A_{\mathrm K}$ satisfying
\[
A_{\mathrm K}(e^x)=A_{\mathrm K}(x)+1,\qquad A_{\mathrm K}'(x)>0\quad(x>0).
\]
Its compositional inverse $T_{\mathrm K}$ satisfies $T_{\mathrm K}(t+1)=\exp(T_{\mathrm K}(t))$ on its domain.
\end{example}

\begin{example}\label{ex:szekeres}
In the case $c = 1$, Szekeres' construction~\cite{Szekeres} gives a real-analytic Abel function $A_*$.
By~\cite[Theorem~2]{Szekeres}, $A_*$ is totally monotonic on $(0,\infty)$, that is, $(-1)^{k+1}A_*^{(k)}(x)>0$ for all $x>0$ and $k\geq1$, and it is the only Abel function for $\E$ with this property, up to an additive constant.

Using $A_*$, we can show that the restriction of $A$ to $[1,\infty)$ in Theorem~\ref{thm:main} cannot in general be omitted.
By~\cite{Szekeres}, we have
\begin{equation}\label{eq:regular-abel-asymptotic}
\lim_{x\to0^+}x^2A_*'(x)=2.
\end{equation}
For $0<\epsilon<1$, the function
\[
A_\epsilon(x)\coloneqq A_*(x)+\frac{\epsilon}{2\pi}\sin(2\pi A_*(x))
\]
is also an Abel function for $\E$.
Indeed, $A_\epsilon'(x)=A_*'(x)(1+\epsilon\cos(2\pi A_*(x)))>0$, and
\[
A_\epsilon(e^x-1) =A_*(x)+1+\frac{\epsilon}{2\pi}\sin(2\pi(A_*(x)+1))=A_\epsilon(x)+1.
\]
Thus, the expansion of the real field by $A_\epsilon|_{[1,\infty)}$ is o-minimal by Theorem~\ref{thm:main}.
We claim that $x^2A_\epsilon'(x)-2$ oscillates near $0^+$.
Using that $A_*(x)\to -\infty$ as $x\to 0^+$, take elements $x_n,y_n>0$ for each $n\geq1$ with $A_*(x_n) = -n$, $A_*(y_n) = -n-1/2$, so $x_n,y_n\to 0$ as $n\to \infty$.
Equation~\eqref{eq:regular-abel-asymptotic} gives
\[
x_n^2A_\epsilon'(x_n)=(1+\epsilon)x_n^2A_*'(x_n) \to2(1+\epsilon),\qquad
y_n^2A_\epsilon'(y_n)=(1-\epsilon)y_n^2A_*'(y_n) \to2(1-\epsilon).
\]
Since $x_{n+1}<y_n<x_n$ and $x_n\to0$, the intermediate value theorem gives infinitely many zeros of $x^2A_\epsilon'(x)-2$ near $0$, which are isolated by analyticity.
As this zero set is definable in the expansion of the real field by the unrestricted function $A_\epsilon$, this expansion is not o-minimal.

We do not know whether the expansion of the real field by $A_*$ itself on $(0,\infty)$ is o-minimal.
\end{example}

\begin{remark}\label{rem:c-large2}
When $c\geq 1$, we can also find a real-analytic Abel function using~\cite[Theorem~4.2]{BonetDomanski}.
Here, $\E$ is only free of fixed points on $(c_0,\infty)$, so we instead apply this theorem to the map $t\mapsto\log\bigl(\E(e^t+c_0)-c_0\bigr)$, with $c_0$ as in Remark~\ref{rem:c-large} for $c>1$ and $c_0 = 0$ for $c = 1$.
This gives $F\colon\R\to\R$ with $F'>0$ and $F\bigl(\log(\E(e^t+c_0)-c_0)\bigr)=F(t)+1$ for $t \in \R$.
Then $A(x)\coloneqq F(\log(x-c_0))$ is an Abel function for $\E$.
\end{remark}

\begin{lemma}\label{lem:transexp}
The function $T$ is transexponential.
\end{lemma}
\begin{proof}
For $w\geq1$ we have $\E(w+1)=e\cdot e^w-c\geq e^w+1$, since $(e-1)e^w>2\geq 1+c$.
By induction on $n$ and monotonicity of $\E$, we have
\[
\E^{\circ n}(y+1)\geq\exp^{\circ n}(y)+1\qquad(n\in\N,\ y\geq1).
\]
Indeed, if this holds for $n$, take $w\coloneqq \exp^{\circ n}(y)\geq1$ to get $\E^{\circ(n+1)}(y+1)\geq\E(w+1)\geq e^w+1$.
Take $x_0$ with $T(x_0)> 2$, so~\eqref{eq:abelT} and the equation above with $y = 1$ give
\[
T(x_0+n) = \E^{\circ n}(T(x_0)) >\E^{\circ n}(2) > \exp^{\circ n}(1)\quad (n \in \N).
\]
Fix $k\geq 1$ and, using that $\exp^{\circ n}(1)-n\to \infty$ as $n\to\infty$, take $N\geq k$ large enough that $\exp^{\circ (n-k)}(1)\geq x_0+n+1$ for $n\geq N$.
Let $y>x_0+N$ and put $n\coloneqq\lfloor y-x_0\rfloor\geq N$.
Then
\[
T(y)\geq T(x_0+n)>\exp^{\circ n}(1)=\exp^{\circ k}\bigl(\exp^{\circ(n-k)}(1)\bigr)\geq\exp^{\circ k}(x_0+n+1)>\exp^{\circ k}(y).\qedhere
\]
\end{proof}

\subsection{Conventions}\label{subsec:conventions}
We henceforth fix once and for all $c\leq1$ and a real-analytic Abel function $A$ for $\E$, with compositional inverse $T$.
Throughout, $d,j,k,m,n,p,q,r \in \N = \{0,1,2,\ldots\}$ and $i,\ell,N \in \N^{>0}$.
For a function $f$, we let $f^{\circ k}$ denote the $k$-fold composition of $f$, with $f^{\circ 0}$ being the identity.

For us, \textbf{smooth} means $C^\infty$.
For a differentiable map $F=(F_1,\ldots,F_r)\colon O\to\R^r$ on an open set $O\subseteq\R^n$, its \textbf{Jacobian matrix} at $x=(x_1,\ldots,x_n)\in O$ is
\[
DF(x)=\left(\frac{\partial F_i}{\partial x_j}(x)\right)_{1\leq i\leq r,\,1\leq j\leq n}.
\]
The map is \textbf{square} when $r=n$.
If the coordinates are split as $x=(x',x'')$, we write $D_{x'}F(x)$ for the submatrix of $DF(x)$ consisting of the columns of partial derivatives with respect to the coordinates of $x'$.
For a smooth map $F\colon O\to\R^r$ with $O \subseteq \R^n$ open, the set of \textbf{regular zeros} of $F$ is
\[
Z_{\reg}(F)=\{x\in O:F(x)=0,\ \rank DF(x)=r\}.
\]
The unique map $F\colon O\to \R^0$ is smooth with $Z_{\reg}(F) = O$.

For a smooth submanifold $M\subseteq\R^n$ and $x\in M$, we write $T_xM\subseteq\R^n$ for its \textbf{tangent space}:\ the set of vectors $\gamma'(0)$ for smooth curves $\gamma\colon(-\delta,\delta)\to M$ with $\delta>0$ and $\gamma(0)=x$.
Let $F\colon O \to \R^r$ be smooth with $O\subseteq \R^n$ open.
If $x\in Z_{\reg}(F)$, then $F$ is a submersion on a neighborhood of $x$, so $Z_{\reg}(F)$ is a smooth $(n-r)$-dimensional submanifold of $\R^n$ and $T_xZ_{\reg}(F)=\ker DF(x)$.

For real-valued functions $f,g$ defined on a half-line $(a,\infty)$, we write $f \preceq g$ if there is $N$ with $|f(x)|\leq N|g(x)|$ for all sufficiently large $x$.
Likewise, we write $f \prec g$ if for all $\epsilon >0$, we have $|f(x)| <\epsilon|g(x)|$ for all sufficiently large $x$.
Note that then $g$ is eventually nonzero and $f(x)/g(x) \to 0$ as $x \to \infty$.
We write $f \asymp g$ if $f\preceq g$ and $g\preceq f$, and $f\sim g$ if $f-g\prec g$, so $f\sim g$ if and only if $f,g$ are eventually nonzero and $f(x)/g(x)\to 1$ as $x\to \infty$.
If $f \preceq 1$, then $f$ is said to be \textbf{bounded}.

\subsection{Outline and strategy}
The key difficulty in proving Theorem~\ref{thm:main} is showing that various square systems of functions given by $A$ and its derivatives, exponentials, restricted analytic functions, and certain compositions thereof have only finitely many regular zeros.
In Section~\ref{sec:systems}, we give a statement $\PP(m,q)$ that asserts exactly this property for systems with $m$ \emph{unbounded coordinates}, which we may think of as being far apart, augmented by $q$ exponentials.

We prove $\PP(m,q)$ by a double induction.
We establish the base case $\PP(0,0)$ at the end of Section~\ref{sec:systems}, and Section~\ref{sec:exp-adjunction} proves the implication $\PP(m,q)\implies\PP(m,q+1)$.
The following sections are devoted to proving $\PP(m,0)$ for $m\geq 1$, assuming $\PP(m',q)$ for all $m'< m$ and all $q$.
An instance of $\PP(m,0)$ is given by a \emph{base system}, a system with no exponentials.

In Section~\ref{sec:ultrapowers-hardy}, we work in an ultrapower $\sR$ of $\R$, establish growth estimates for $A$ and its derivatives, and use Hardy-field arguments to approximate the iterated logarithms $\log^{\circ n}(s)$ in terms of $s$ and the derivatives $A^{(r)}(s)$ for positive infinite $s \in \sR$.
Section~\ref{sec:separated} combines these estimates with Hermite interpolation to show that a base system has no regular zero in $\sR$ whose unbounded coordinates are \emph{logarithmically separated}.
Here, logarithmic separation means that our unbounded coordinates are infinitely far apart, even after applying any number of iterates of the logarithm.
In Section~\ref{sec:regular}, we show for $m\geq 1$ that if $\PP(m',q)$ holds for all $m'< m$ and all $q$, then any nonstandard regular zero of a base system with $m$ unbounded coordinates is necessarily logarithmically separated.
Combining these results, we see that any such base system has no nonstandard regular zeros, hence a finite set of regular zeros, completing the induction.
We deduce o-minimality from this finiteness theorem in Section~\ref{sec:omin}, combining Lion's uniform fiber bounds with Wilkie's theorem of the complement.

In Section~\ref{sec:optimality}, we show that Theorem~\ref{thm:main} is optimal:\ real-analytic Abel functions for $e^x-b$ and $e^x-c$ cannot both be added to an o-minimal expansion of the real field unless $b=c$ and they differ by a constant.

\begin{remark}\label{rem:used}
With an eye towards future generalizations, we document here which properties of $A$ are used where.
Sections~\ref{sec:systems} and~\ref{sec:exp-adjunction} and Lemmas~\ref{lem:merge} and~\ref{lem:bound} only use that $A$ is real analytic on $(0,\infty)$.
Apart from Lemma~\ref{lem:transexp} above, the Abel equation itself is used in Subsections~\ref{subsec:ultrapower} and~\ref{subsec:hardy} to show that $T$ belongs to a Hardy field.
The only other use of the Abel equation in the proof of Theorem~\ref{thm:main} is in Lemma~\ref{lem:lift}.
Subsection~\ref{subsec:scales} and Section~\ref{sec:separated} use analyticity of $A$, along with the fact that $T$ is transexponential and belongs to a Hardy field.
Finally, Section~\ref{sec:omin} only uses analyticity and finiteness of sets of regular zeros (Theorem~\ref{thm:regular}).
\end{remark}

\section{Finiteness of regular zeros and the property \texorpdfstring{$\PP(m,q)$}{P(m,q)}}\label{sec:systems}

\begin{definition}[Configurations]\label{def:configuration}
Fix $m,p,n\in\N$, put $\nu=m+p+n$, and choose a bounded open box
\[
U=\prod_{j=1}^p(\alpha_j,\beta_j),\quad (\alpha_j<\beta_j \in \R).
\]
We define the \textbf{coefficient algebra}
\[
\cA(U)\coloneqq\bigl\{h\colon U\to\R:h = \widetilde{h}|_U\text{ for some open }V \supseteq \overline U\text{ and some }\widetilde{h} \in C^\omega(V)\bigr\},
\]
where $C^\omega(V)$ is the set of real-analytic functions $V\to \R$.
Each $h\in \cA(U)$ extends uniquely to a continuous function on $\overline U$.
When $p = 0$, $\cA(U) = \cA(\R^0) = \R$.

For each $i \in \{1,\ldots,m\}$, choose $k_i\in\N$ and functions
$b_{i,1},\ldots,b_{i,k_i}\in\cA(U)$ called \textbf{offsets}.
An offset list may be empty, and offsets need not be distinct.
Choose real numbers $R\geq\epsilon>0$, called the \textbf{bound} and the \textbf{margin} respectively, satisfying the condition
\begin{equation}\label{eq:margin}
R+b_{i,\ell}(w)\geq\epsilon \quad(i\leq m,\ \ell\leq k_i,\ w\in\overline U).
\end{equation}
Then an \textbf{$(m,p,n)$-configuration} $\cC$ consists of the numbers $m$, $p$, and $n$, the box $U$, the offsets $b_{i,\ell}$, the bound $R$, and the margin $\epsilon$.

We set $\Omega\coloneqq (R,\infty)^m\times U\times\R^n\subseteq\R^\nu$, and we consider functions on $\Omega$ as functions in the variables $(s,w,y)$, where the variables $s = (s_1,\ldots,s_m)$ are called the \textbf{unbounded coordinates}, the variables $w = (w_1,\ldots,w_p)$ are called the \textbf{bounded coordinates}, and the variables $y= (y_1,\ldots,y_n)$ are called the \textbf{auxiliary coordinates}.
Note that the offsets and coefficients (elements of the coefficient algebra) depend only on $w$.
\end{definition}

For the rest of this section, we fix an $(m,p,n)$-configuration $\cC=(m,p,n,U,(b_{i,\ell}),R,\epsilon)$.
We define the \textbf{base algebra} $\cB_0 \subseteq C^\omega(\Omega)$ as follows:
\begin{equation}\label{eq:base-generators}
\cB_0\coloneqq\cA(U)\left[s_1,\ldots,s_m,y_1,\ldots,y_n,\left( A^{(r)}(s_i+b_{i,\ell}(w))\right)_{ i\leq m, \ell\leq k_i,0\leq r}\right].
\end{equation}
The margin condition~\eqref{eq:margin} ensures that $s_i+b_{i,\ell}(w)>0$ on $\Omega$, so each $A^{(r)}(s_i+b_{i,\ell}(w))$ is defined and $\cB_0$ is a subalgebra of $C^\omega(\Omega)$.

A \textbf{finite exponential list} $(g_1,\ldots,g_q)$ of length $q$ is given recursively by
\[
g_j\in\cB_{j-1},\qquad \cB_j\coloneqq \cB_{j-1}[e^{g_j}] \quad(1\leq j\leq q).
\]
Then $\cB_q$ is again a subalgebra of $C^\omega(\Omega)$.
We impose no restriction on each $g_j$ other than belonging to $\cB_{j-1}$.
Note that the base algebra $\cB_0$ depends only on the $(m,p,n)$-configuration, but $\cB_q$ very much depends on the given exponential list.

We let $\cB_\infty\subseteq C^\omega(\Omega)$ be the union of all algebras $\cB_q$ over all finite exponential lists.
We call $\cB_{\infty}$ the \textbf{exponential closure algebra}, a name justified by the following lemma:

\begin{lemma}\label{lem:exp-closure}
$\cB_\infty$ is a subalgebra of $C^\omega(\Omega)$, and it is the smallest subalgebra containing $\cB_0$ and closed under the exponential map.
\end{lemma}
\begin{proof}
Every subalgebra of $C^\omega(\Omega)$ containing $\cB_0$ and closed under the exponential map clearly contains each $\cB_q$, and so contains $\cB_\infty$.
Thus we need only show that $\cB_\infty$ is a subalgebra closed under $\exp$.
Given two finite exponential lists $(g_1,\ldots,g_q)$ and $(h_1,\ldots,h_r)$, their concatenation $(g_1,\ldots,g_q,h_1,\ldots,h_r)$ is a finite exponential list, so every finite subset of $\cB_\infty$ belongs to the algebra associated to a single finite exponential list.
This shows that $\cB_\infty$ is a subalgebra of $C^\omega(\Omega)$.
Finally, if $g\in \cB_q \subseteq \cB_\infty$, then $\cB_q[e^g]\subseteq \cB_\infty$, so $\cB_\infty$ is closed under $\exp$.
\end{proof}

\begin{definition}\label{def:systems}
We define a \textbf{system} to be a square map $F = (F_1,\ldots,F_\nu) \colon \Omega\to \R^\nu$ with each $F_i \in \cB_\infty$.
If each $F_i \in \cB_0$, then $F$ is said to be a \textbf{base system}.
If we need to indicate the dependence on the configuration $\cC$, we call $F$ a \textbf{$\cC$-system}.
\end{definition}

\begin{remark}\label{rem:analytic-extension}
Note that any element of $\cB_\infty$ only involves finitely many functions in $\cA(U)$ (either as coefficients or as offsets), and only uses finitely many derivatives of $A$.
Using also the margin condition~\eqref{eq:margin}, we see that for any point $x \in \overline \Omega \subseteq \R^\nu$, every element of $\cB_\infty$ (hence every system) extends analytically to an open neighborhood of $x$.
\end{remark}

The following fact is easy to verify.

\begin{fact}\label{fact:differential-closure}
Fix a finite exponential list $(g_1,\ldots,g_q)$.
Then $\cB_q$ is closed under partial derivatives:\ we have $\partial_{x_k}\cB_q\subseteq \cB_q$ for $k = 1,\ldots,\nu$ where $(x_1,\ldots,x_\nu)\coloneqq(s,w,y)$.
It follows that for every system $F\in \cB_q^\nu$, the determinant of the Jacobian $\det DF$ belongs to $\cB_q$.
\end{fact}

The assertion $\PP(m,q)$ is the following statement:
\begin{enumerate}[align=left, labelindent=\parindent, leftmargin=!, labelwidth=\widthof{$\PP(m,q)$:}]
\item[$\PP(m,q)$:]
For all $p,n \in \N$, every $(m,p,n)$-configuration, every finite exponential list of length $q$, and every system $F \in \cB_q^\nu$, the set $Z_{\reg}(F)$ is finite.
\end{enumerate}
Note that we do not assert any common bound on the size of $Z_{\reg}(F)$; it may well depend on our system $F$.

\begin{remark}\label{rem:systems-exp-closure}
By the proof of Lemma~\ref{lem:exp-closure}, every system belongs to $\cB_q^\nu$ for some finite exponential list $(g_1,\ldots,g_q)$.
Thus, $\PP(m,q)$ holds for all $q$ if and only if for each configuration $\cC$ with $m$ unbounded coordinates, every $\cC$-system has only finitely many regular zeros.
\end{remark}

The main result we need for Theorem~\ref{thm:main} is the following.

\begin{theorem}\label{thm:regular}
The assertion $\PP(m,q)$ holds for every $m$ and $q$.
\end{theorem}
As noted in~\cite[p.~24]{DriesMiller}, any smooth square map definable in an o-minimal structure has a discrete set of regular zeros by the inverse function theorem, hence only finitely many regular zeros by o-minimality (in particular, $\PP(m,q)$ is a consequence of Theorem~\ref{thm:main}).
The next few sections are devoted to proving Theorem~\ref{thm:regular} by a double induction on $m$ and $q$.
The final proof is given at the end of Section~\ref{sec:regular}.
We first establish the base case $\PP(0,0)$.

\begin{proposition}\label{prop:base-case}
The assertion $\PP(0,0)$ holds.
\end{proposition}
\begin{proof}
Fix a $(0,p,n)$-configuration with domain $\Omega \subseteq \R^{p+n}$.
As there are no unbounded coordinates, every function in $\cB_0$ is definable in $\R_{\an}$, so every system $F \in \cB_0^{p+n}$ is definable in $\R_{\an}$.
As $\R_{\an}$ is o-minimal~\cite{Gab68,vdD86}, the set $Z_{\reg}(F)$ is finite.
\end{proof}

Note that a system for a $(0,p,n)$-configuration is definable in $\R_{\an,\exp}$, so we could instead use o-minimality of $\R_{\an,\exp}$~\cite{DriesMiller} to deduce $\PP(0,q)$ for every $q$.
We do not need this, as $\PP(0,q)$ also follows from Propositions~\ref{prop:base-case} and~\ref{prop:exp}.

\section{Adjoining exponentials}\label{sec:exp-adjunction}

In this section, we prove the implication $\PP(m,q)\implies\PP(m,q+1)$.
Here is the idea behind the implication:\ let $F$ be a system of $\nu$ equations in $\nu$ variables whose components involve a new exponential $e^g$ with $g \in \cB_{q}$.
Replacing $e^g$ by a new variable $z$ gives $\nu$ equations in $\nu+1$ variables, whose regular zeros form a smooth curve, and the regular zeros of $F$ correspond to zeros of the function $\log z-g$ on this curve.
Lemmas~\ref{lem:curve-counting} and~\ref{lem:one-manifold-zeros} below reduce finiteness of the zeros of such a function on such a curve to finiteness of the regular zeros of a square smooth map.
This approach uses ideas from Khovanski\u{\i}'s analog of Rolle's theorem~\cite[Chapter~III]{Khovanskii}.

The next lemma, which gives a bijection between regular zeros of two smooth square maps, will be used several times.

\begin{lemma}\label{lem:regularity-operations}
Let $\Omega\subseteq\R^\nu$ and $\Omega'\subseteq\R^{\nu+k}$ be open.
Let $G\colon\Omega'\to\R^k$ be a smooth map whose zeros are all regular, and let $\pi\colon\Omega'\to\Omega$ be smooth such that $\pi|_{Z_{\reg}(G)}$ is a diffeomorphism onto an open subset $O\subseteq\Omega$.
Suppose that smooth maps $F\colon\Omega\to\R^\nu$ and $\widetilde{F}\colon\Omega'\to\R^\nu$ satisfy $\widetilde{F}=F\circ\pi$ on $Z_{\reg}(G)$.
Then $\pi$ restricts to a bijection
\[
Z_{\reg}((\widetilde F,G))\to Z_{\reg}(F)\cap O.
\]
\end{lemma}
\begin{proof}
Put $Z\coloneqq G\inv(0)=Z_{\reg}(G)$, so $Z$ is a smooth $\nu$-dimensional submanifold of $\Omega'$.
For $x\in Z$, we have $\widetilde F(x)=0$ if and only if $F(\pi(x))=0$.
At such a point, $T_xZ=\ker DG(x)$, so
\[
\ker D(\widetilde F,G)(x)=\ker DG(x)\cap\ker D\widetilde F(x)=\ker D(\widetilde F|_Z)(x).
\]
Since $\pi|_Z\colon Z\to O$ is a diffeomorphism, $D(\pi|_Z)(x)\colon T_xZ\to T_{\pi(x)}O$ is a linear isomorphism.
Differentiating $\widetilde F|_Z=F\circ(\pi|_Z)$ gives $D(\widetilde F|_Z)(x)=DF(\pi(x))D(\pi|_Z)(x)$, so $D(\pi|_Z)(x)$ maps $\ker D(\widetilde F|_Z)(x)$ onto $\ker DF(\pi(x))$.
The Jacobians of $(\widetilde F,G)$ and $F$ are square, so the diffeomorphism $\pi|_Z\colon Z\to O$ takes $Z_{\reg}((\widetilde F,G))$ bijectively onto $Z_{\reg}(F)\cap O$.
\end{proof}

We will also need the following consequence of Sard's theorem:

\begin{fact}[{\cite[Chapter~1, \S7, p.~43]{GuilleminPollack}}]\label{fact:generic-morse}
Let $V \subseteq \R^d$ be a smooth submanifold and $f\colon V \to \R$ a smooth function.
Then there is a Lebesgue measure zero set $X \subseteq \R^d$ such that for all $b \in \R^d \setminus X$, all critical points of the function
\[
f_b(x) \coloneqq f(x) +b_1x_1+ \cdots + b_dx_d
\]
are nondegenerate.
\end{fact}

\begin{lemma}\label{lem:curve-counting}
Let $O\subseteq\R^{d+1}$ be open, let $\widetilde F\colon O\to\R^{d}$ be smooth, and assume $V$ is a relatively open subset of the regular zeros of $\widetilde F$.
Let $h\colon O\to\R$ be a smooth function that does not vanish on $V$, and suppose that for each real $M\geq 0$, the set $\{x \in V : \|x\|^2+h(x)^{-2} \leq M\}$ is compact.
For $a\in\R^{d+1}$, define $\Psi_a\colon O\to\R$ by
\[
\Psi_a(x) \coloneqq\det\begin{pmatrix}
D\widetilde F(x)\\h(x)^3(x-a)-Dh(x)
\end{pmatrix},
\]
where $x -a = (x_1-a_1,\ldots,x_{d+1}-a_{d+1})$ is a row vector.
Then there is $a\in\R^{d+1}$ such that every connected component of $V$ contains a regular zero of the map $(\widetilde F,\Psi_a)$.
\end{lemma}
\begin{proof}
For $a\in\R^{d+1}$, consider the function $\psi_a$ on $\{x\in O: h(x)\neq0\}$ given by
\[
\psi_a(x)\coloneqq\|x-a\|^2+h(x)^{-2}.
\]
Apply Fact~\ref{fact:generic-morse} to $\psi_0$ on the smooth curve $V$ to choose $b\in\R^{d+1}$ such that $x\mapsto\psi_0(x)+b\cdot x$ has only nondegenerate critical points.
Taking $a\coloneqq -b/2$, we have $\psi_a(x)=\psi_0(x)+b\cdot x+\|a\|^2$, so the same holds for $\psi_a$.
We will first show that every connected component of $V$ contains a critical point of $\psi_a$, and we will then show that each critical point is a regular zero of $(\widetilde F,\Psi_a)$.

For the first part, let $C$ be a connected component of $V$, let $x' \in C$ and set $M \coloneqq 2\psi_a(x') + 2\|a\|^2$.
As $\|x\|^2\leq (\|x-a\|+\|a\|)^2 + (\|x-a\|-\|a\|)^2 = 2\|x-a\|^2+2\|a\|^2$, we have $\|x\|^2+h(x)^{-2}\leq 2\psi_a(x)+ 2\|a\|^2$, which gives
\[
\{x \in C:\psi_a(x) \leq \psi_a(x')\} \subseteq \{x \in V: \|x\|^2+h(x)^{-2}\leq M\}.
\]
The latter set is compact by assumption, and so $\{x \in C:\psi_a(x) \leq \psi_a(x')\}$ is closed in $V$ and contained in a compact subset of $V$, hence compact.
Thus $\psi_a$ achieves a minimum on this set, which is also a minimum on $C$, so a local minimum on $V$ and a critical point of $\psi_a$.

We have $D\psi_a(x)=2(x-a)-2h(x)^{-3}Dh(x)$, so $h(x)^3(x-a)-Dh(x)=\tfrac{h(x)^3}{2}D\psi_a(x)$, and hence for $x\in V$,
\begin{equation}\label{eq:Psi-via-psi}
\Psi_a(x)=\frac{h(x)^3}{2}\det\begin{pmatrix}D\widetilde F(x)\\D\psi_a(x)\end{pmatrix}.
\end{equation}
Let $x_0 \in V$ be a (necessarily nondegenerate) critical point of $\psi_a$, so~\eqref{eq:Psi-via-psi} gives $(\widetilde F,\Psi_a)(x_0) = 0$.
We need to show that $\ker D(\widetilde F,\Psi_a)(x_0)$ is trivial.
For $1\leq j\leq d+1$, let $\eta_j$ be the cofactor $(-1)^{d+1+j}\det\bigl(\frac{\partial \widetilde F}{\partial x_i}\bigr)_{i\neq j}$ and let $\eta \coloneqq (\eta_1,\ldots,\eta_{d+1})$.
Then for $x \in V$ and $v \in \R^{d+1}$, we have
\[
v\cdot \eta(x) = \det\begin{pmatrix}D\widetilde F(x)\\v\end{pmatrix}.
\]
In particular, $\eta(x) \in \ker D\widetilde F(x) = T_xV$ for $x \in V$.
As $D\widetilde F(x)$ has rank $d$ for all $x \in V$, $\eta$ is a smooth nonzero vector field on $V$, so $\eta(x_0)$ spans $\ker D\widetilde F(x_0)$.
Thus, it is enough to show that $D\Psi_a(x_0)\cdot \eta(x_0) \neq 0$.

Let $\gamma$ be an integral curve of $\eta$ in $V$ with $\gamma(0)=x_0$, so $(f\circ\gamma)'(t)=Df(\gamma(t))\cdot\eta(\gamma(t))$ for any smooth $f$.
We have $(\psi_a\circ\gamma)'(0)=0\neq (\psi_a\circ\gamma)''(0)$, as $x_0$ is a nondegenerate critical point of $\psi_a$, and we have
\[
\Psi_a(\gamma(t))=\frac{h(\gamma(t))^3}{2}\,(\psi_a\circ\gamma)'(t)
\]
by~\eqref{eq:Psi-via-psi}.
Differentiating at $t=0$ gives
\[
D\Psi_a(x_0)\cdot\eta(x_0)=(\Psi_a\circ\gamma)'(0)=\frac{h(x_0)^3}{2}\,(\psi_a\circ\gamma)''(0)\neq0.\qedhere
\]
\end{proof}

Bounding the number of connected components of a set defined by equations by the number of nondegenerate critical points of a generic function goes back to Milnor~\cite{Milnor64}.
Fu~\cite{Fu2026} uses a related argument, based on the weak Morse inequalities, in her reduction of o-minimality to a regularity property.
The next lemma is an easy consequence of the classification of smooth one-dimensional manifolds.

\begin{lemma}\label{lem:one-manifold-zeros}
Let $C\subseteq\R^n$ be a connected smooth one-dimensional submanifold, and let $f$ be a smooth real-valued function on an open neighborhood of $C$ such that $Df(w)$ does not vanish on $T_wC$ for each $w \in C$.
Then $f$ has at most one zero on $C$.
\end{lemma}
\begin{proof}
By the classification of one-dimensional manifolds~\cite[Appendix]{MilnorTopology}, $C$ is diffeomorphic to a circle or to an open interval.
If $C$ is a circle, then $f|_C$ would have a critical point at a maximum, so $C$ is an interval.
Then, for a diffeomorphism $\gamma\colon(0,1)\to C$, two distinct zeros of $f$ on $C$ would give a critical point of $f\circ\gamma$ by Rolle's theorem, hence one of $f|_C$.
Hence $f$ has at most one zero on $C$.
\end{proof}

\begin{proposition}[Exponential adjunction]\label{prop:exp}
For all $m,q \in \N$, $\PP(m,q)$ implies $\PP(m,q+1)$.
\end{proposition}
\begin{proof}
Fix an $(m,p,n)$-configuration $\cC$ with domain $\Omega \subseteq \R^{\nu}$, an exponential list $(g_1,\ldots,g_{q})$, an element $g \in \cB_q$, and a system $F \in (\cB_q[e^{g}])^{\nu}$.
We would like to show $Z_{\reg}(F)$ is finite.
Let $z$ be a new auxiliary coordinate and let $P_i\in\cB_q[z]$ for $i=1,\dots,\nu$ be such that $F_i=P_i(e^{g})$.
Write $P_i(x,z)$ to denote the dependence of the coefficients of $P_i$ on $x \in \Omega$, so $F_i(x) = P_i(x,e^{g(x)})$.

Let $\cC_z$ be the $(m,p,n+1)$-configuration with the same box $U$, offsets, bound, and margin as $\cC$, new auxiliary coordinate $z$, and domain $\Omega\times\R$.
We view functions on $\Omega$ as functions on $\Omega\times\R$ that do not depend on $z$.
Then $(g_1,\ldots,g_q)$ is also an exponential list for $\cC_z$, and the corresponding algebras are $\cB_j[z]$ for $j\leq q$.
Define $G\colon \Omega \times \R \to \R$ by $G(x,z) \coloneqq z-e^{g(x)}$.
Since $\frac{\partial G}{\partial z} = 1$, all zeros of $G$ are regular.
Define $\pi\colon \Omega \times \R \to \Omega$ by $\pi(x,z) \coloneqq x$, so $\pi$ maps $Z_{\reg}(G) = \{(x,e^{g(x)}) : x \in \Omega\}$ diffeomorphically onto $\Omega$.
Define $\widetilde{F}\colon \Omega \times \R \to \R^{\nu}$ by
\[
\widetilde{F}(x,z) \coloneqq (P_1(x,z),\dots,P_{\nu}(x,z)),
\]
so $F(\pi(x,e^{g(x)})) = F(x) = \widetilde{F}(x,e^{g(x)})$.
By Lemma~\ref{lem:regularity-operations}, $x \in \Omega$ is a regular zero of $F$ if and only if $(x,e^{g(x)})$ is a regular zero of $(\widetilde{F},G)$.

Define $J\colon \Omega \times \R \to \R$ by
\[
J(x,z)\coloneqq \det\begin{pmatrix}
D_x\widetilde F(x,z)&D_z\widetilde F(x,z)\\-z\,Dg(x)&1
\end{pmatrix}.
\]
Then $J(x,e^{g(x)}) = \det D(\widetilde{F},G)(x,e^{g(x)})$, so $x \in \Omega$ is a regular zero of $F$ if and only if $\widetilde{F}(x,e^{g(x)}) = 0\neq J(x,e^{g(x)})$.
Let 
\[
V\coloneqq Z_{\reg}(\widetilde{F}) \cap \{(x,z) \in \Omega \times \R^{>0} : J(x,z)\neq0\},
\]
so $V$ is a relatively open subset of $Z_{\reg}(\widetilde F)$ and $x \in Z_{\reg}(F)$ if and only if $(x,e^{g(x)})\in V$.
We will use Lemma~\ref{lem:curve-counting} to bound the number of connected components of $V$.

Writing $x \in \Omega$ as $x = (s_1,\dots,s_m,w_1,\dots,w_p,y_1,\dots,y_n)$, define $h\colon \Omega \times \R \to \R$ by
\[
h(x,z) \coloneqq zJ(x,z)\prod_{i=1}^m(s_i-R)\prod_{j=1}^p(w_j-\alpha_j)(\beta_j-w_j).
\]
By Fact~\ref{fact:differential-closure}, $J$ lies in $\cB_q[z]$, so $h$ does as well.
By the definition of $V$, each factor of $h$ is nonzero on $V$, hence $h$ does not vanish on $V$ either.
We check the compactness hypothesis of Lemma~\ref{lem:curve-counting}.
Let $M\geq0$ and $S\coloneqq\{(x,z)\in V:\|(x,z)\|^2+h(x,z)^{-2}\leq M\}$.
If $M=0$, then $S$ is empty, so we may assume $M>0$.
On $S$ we have $\|(x,z)\|\leq\sqrt M$ and $|h(x,z)|\geq M^{-1/2}$.
Let $(x_0,z_0)$ be a limit point of $S$ in $\R^{\nu+1}$, so $x_0\in\overline\Omega$ and $z_0\geq0$.
By Remark~\ref{rem:analytic-extension}, the entries in the determinant defining $J$ extend continuously to a neighborhood of $(x_0,z_0)$.
The product formula for $h$ therefore gives a continuous extension $H$ of $h$ to this neighborhood.
Since $|h|\geq M^{-1/2}$ on $S$, we have $|H(x_0,z_0)|\geq M^{-1/2}$.
If $x_0\in\partial\Omega$ or $z_0=0$, one of the coordinate factors in the product for $H(x_0,z_0)$ vanishes, contradicting $|H(x_0,z_0)|\geq M^{-1/2}$.
Thus $x_0\in\Omega$ and $z_0>0$, so $\widetilde F(x_0,z_0)=0$ by continuity.
Now $h(x_0,z_0)=H(x_0,z_0)\neq0$, so $J(x_0,z_0)\neq0$.
Hence $D\widetilde F(x_0,z_0)$ has rank $\nu$ and $(x_0,z_0)\in V$.
Since $h$ is continuous and nonzero on $V$, the function $\|\cdot\|^2+h^{-2}$ is continuous on $V$, so $(x_0,z_0)\in S$.
Therefore $S$ is closed and bounded in $\R^{\nu+1}$, hence compact.
By Lemma~\ref{lem:curve-counting}, we find $a \in \R^{\nu+1}$ such that the number of connected components of $V$ is bounded by the number of regular zeros of $(\widetilde{F},\Psi_a)$, where $\Psi_a$ is the map constructed in that lemma.
Then $\Psi_a\in\cB_q[z]$ by Fact~\ref{fact:differential-closure}, so $(\widetilde{F},\Psi_a)$ is a $\cC_z$-system, $Z_{\reg}((\widetilde{F},\Psi_a))$ is finite by $\PP(m,q)$, and $V$ has finitely many connected components as desired.

Since the function $f(x,z) = \log z-g(x)$ satisfies
\[
\det\begin{pmatrix}
D\widetilde F(x,z)\\Df(x,z)
\end{pmatrix} = J(x,z)/z \ne 0
\]
for all $(x,z) \in V$, we have $D(f|_V)(x,z)\neq0$, as $T_{(x,z)}V=\ker D\widetilde F(x,z)$.
By Lemma~\ref{lem:one-manifold-zeros}, $f$ has at most one zero on each connected component of $V$.
By the choice of $V$, the zeros of $f$ in $V$ are exactly the points $(x,e^{g(x)})$ with $x\in Z_{\reg}(F)$, so $Z_{\reg}(F)$ is finite.
\end{proof}

\section{Ultrapowers and Hardy fields}\label{sec:ultrapowers-hardy}

Working in an ultrapower of $\R$, we prove growth estimates for $A$ and its derivatives.
Using these estimates, we show that $T$ lies in a Hardy field.
From this, we show that for large $s$, the iterated logarithms $\log^{\circ n}(s)$ can be approximated by logarithms of rational functions in $s$ and the derivatives $A^{(r)}(s)$.
These approximations play a key role in our proof of Proposition~\ref{prop:separated}.

\subsection{Ultrapowers and dominance}\label{subsec:ultrapower}

Let $\cU$ be a nonprincipal ultrafilter on $\N$.
We let $\sR\coloneqq\R^{\N}/\cU$ be the ultrapower, with respect to this ultrafilter, of $\R$ equipped with all functions and subsets of all $\R^k$.
We identify $\R$ with its diagonal image in $\sR$.
By {\L}o\'s's theorem, $\sR$ is an elementary extension of $\R$ equipped with all functions and subsets of all $\R^k$; we refer to uses of this as \emph{transfer}.
For $D\subseteq\R^k$ and a function $f \colon D\to \R$, we will sometimes write ${}^*D$ and ${}^*f$ for the interpretations of $D$ and $f$ in $\sR$, though we often continue to just use $D$ and $f$ for these interpretations when no ambiguity will arise.
For a smooth map $F\colon O\to\R^r$ with $O\subseteq\R^n$ open, we call the elements of ${}^*Z_{\reg}(F)\subseteq{}^*O$ the \textbf{regular zeros of $F$ in $\sR$}.

An element $s\in\sR$ is \textbf{bounded} if $|s|\leq n$ for some $n$, and \textbf{infinitesimal} if $|s|\leq1/n$ for all $n\geq1$.
It is \textbf{infinite} if it is unbounded, that is, $|s|>\R$, and \textbf{positive infinite} if $s>\R$.
Finally, we say that $s$ is \textbf{standard} if $s \in \R$ and \textbf{nonstandard} otherwise.
We extend these notions to tuples, so a tuple $s = (s_1,\ldots,s_k)$ is bounded (respectively, infinitesimal, positive infinite, standard) if each $s_i$ is.

The bounded elements form a subring $\cO$ of $\sR$, and the infinitesimals form an ideal $\fm$ of $\cO$.
We use the following dominance relations:\ for $s,t\in\sR$,
\begin{alignat*}{2}
s\preceq t\ &\iff s\in\cO t,&\qquad s\prec t\ &\iff t\neq0\text{ and }s\in\fm t,\\
s\asymp t\ &\iff s\preceq t\text{ and }t\preceq s,&\qquad s\sim t\ &\iff s-t\prec t.
\end{alignat*}
The following routine fact connects these relations to the relations we introduced for real-valued functions in Subsection~\ref{subsec:conventions}.

\begin{fact}\label{fact:germ-transfer}
Let $f,g$ be real-valued functions defined on a half-line $(a,\infty)$.
Then $f\prec g$ if and only if $f(s)\prec g(s)$ for every positive infinite $s\in\sR$.
The same holds for $\preceq$, $\asymp$, and $\sim$.
\end{fact}

The next fact can be deduced via a straightforward induction on $k$, using that $\log(1+\fm) \subseteq \fm$.

\begin{fact}\label{fact:L-log}
For each positive infinite $t\in\sR$ and each $k$, we have $L^{\circ k}(t)-\log^{\circ k}(t)\in\fm$.
In particular, $L^{\circ k}(t)\sim\log^{\circ k}(t)$.
\end{fact}

Before we give our growth estimates for the derivatives of $A$, we investigate how these derivatives behave under composition with $\E$.

\begin{lemma}\label{lem:shift-derivatives}
For every $r\geq1$ and every $x>0$, we have
\[
A^{(r)}(\E(x))=e^{-rx}\sum_{j=1}^r s(r,j)A^{(j)}(x),
\]
where $s(r,j)$ is the signed Stirling number of the first kind.
\end{lemma}
\begin{proof}
For $r=1$, this is the derivative of the Abel equation, as $\E'(x)=e^x$ and $s(1,1)=1$.
For arbitrary $r\geq 1$, this follows by induction, differentiating once more and using $\E'(x)=e^x$ and the recurrence $s(r+1,j) = -rs(r,j)+s(r,j-1)$ with $s(r,0)=s(r,r+1)=0$.
\end{proof}

\begin{lemma}\label{lem:prectest}
Let $f$ be a continuous real-valued function defined on a half-line $(a,\infty)$.
If $f\circ \E \prec f$, then $f \prec 1$.
\end{lemma}
\begin{proof}
As $f \circ \E \prec f$, we find $N>\max(1,a)$ such that $|f \circ \E|<|f|/2$ on $[N,\infty)$.
Then $\E(N)>N>a$ and for $y\geq 1$, Taylor expansion gives $\E(y)-y>y^2/2\geq1/2$, so the intervals
\[
\left[\E^{\circ n}(N),\E^{\circ(n+1)}(N)\right)
\]
partition $[N,\infty)$.
Let $M \coloneqq \sup_{N\leq u\leq \E(N)}|f(u)|$.
Then for real $y \in [N,\infty)$, we have $y=\E^{\circ n}(u)$ for a unique $n$ and a unique $u\in[N,\E(N))$, so
\[
|f(y)| = |f(\E^{\circ n}(u))|\leq|f(u)|/2^n\leq M/2^n.
\]
As $y$ tends to infinity, this unique $n$ does as well, so $f\prec 1$.
\end{proof}

\begin{lemma}\label{lem:growth}
Let $s\in\sR$ be positive infinite.
\begin{enumerate}
\item\label{growth1} $1\prec A(s)\prec \log^{\circ (n+1)}(s)$ for every $n$.
\item\label{growth2} $A^{(r)}(s)\prec s^{-r}$ for every $r\geq1$.
\item\label{growth3} $s^{3/2}A'(s)>\R$.
\end{enumerate}
\end{lemma}
\begin{proof}
For~\eqref{growth1}, we have $A(s)\succ1$, as $A$ is increasing and unbounded.
Applying Lemma~\ref{lem:transexp} to $A(s)$ via transfer, we have $s = T(A(s))>\exp^{\circ(n+2)}(A(s))$, so $A(s)< \log^{\circ(n+2)}(s)\prec\log^{\circ(n+1)}(s)$.
For~\eqref{growth2}, fix $r\geq1$ and put $M(x)=\max_{1\leq j\leq r}|A^{(j)}(x)|$.
As $\sum_{i\leq j}|s(j,i)| = j!\leq r!$ and $e^{-jx}\leq e^{-x}$ for $1\leq j\leq r$ and $x>0$, the expression in Lemma~\ref{lem:shift-derivatives} gives
\[
M(\E(x)) \leq r!e^{-x}M(x)\quad \text{for }x>0.
\]
As $M$ is continuous and $M(x)>0$ for large $x$, we have $M\circ \E \prec M$, so $M \prec 1$ by Lemma~\ref{lem:prectest}.
Let $t \coloneqq L(s)$, so $t$ is also positive infinite.
By Fact~\ref{fact:germ-transfer} and Lemma~\ref{lem:shift-derivatives}, we have
\[
s^rA^{(r)}(s) = (1-c e^{-t})^r\sum_{j=1}^r s(r,j)A^{(j)}(t) \preceq M(t) \prec 1,
\]
so $A^{(r)}(s)\prec s^{-r}$.
Finally, for~\eqref{growth3}, we apply Lemma~\ref{lem:shift-derivatives} with $r = 1$ and compute
\[
\frac{s^{3/2}A'(s)}{\E(s)^{3/2}A'(\E(s))}=\frac{s^{3/2}}{(1-c e^{-s})^{3/2}e^{s/2}}\prec 1.
\]
Then $s^{3/2}A'(s) \succ 1$ by Lemma~\ref{lem:prectest} and Fact~\ref{fact:germ-transfer}, so $s^{3/2}A'(s)>\R$, as both $s^{3/2}$ and $A'(s)$ are positive.
\end{proof}

\subsection{Hardy fields}\label{subsec:hardy}

A \textbf{Hardy field} is a field $H$ of germs at $+\infty$ of real-valued functions that is closed under differentiation:\ if the germ of $f$ belongs to $H$, then $f$ must be eventually differentiable and the germ of $f'$ must also belong to $H$.
We let $x$ denote the germ of the identity function, and we identify each real number with the germ of the corresponding constant function.

A germ $f$ is said to be \textbf{hardian} if it belongs to a Hardy field.
The existence of hardian transexponential germs goes back to Sj\"{o}din~\cite{Sjoden}, and Boshernitzan first showed that solutions to certain Abel equations like the ones considered here are hardian~\cite{Boshernitzan1986}.
While Boshernitzan's proof can be adapted to our setting, we instead use a test developed in~\cite{ADHHardy}.

Let $H$ be a Hardy field containing $\R$.
We will conflate germs $f,g,h \in H$ with representative functions, and we use the relations $\preceq$, $\prec$, $\asymp$, $\sim$ for germs from Subsection~\ref{subsec:conventions}.
Every $f \in H$ is either eventually zero, eventually positive, or eventually negative, and $f$ has a limit in $\R\cup\{-\infty,+\infty\}$ (so $f$ is either bounded or $f \succ 1$).
We let $H^{>\R}\coloneqq\{f\in H:f>\R\}$ consist of all of the germs with limit $+\infty$, so $f \in H^{>\R}$ if and only if $f>0$ and $f \succ 1$.

As discussed in~\cite[Section~9.1]{ADHBook}, Hardy fields are \emph{asymptotic with small derivation}.
Thus, for $f,g \in H$, we have
\[
f \prec 1\implies f'\prec 1,\qquad f \prec g \not\asymp 1\implies f'\prec g',\qquad f\sim g\not\asymp 1 \implies f'\sim g'.
\]
As shown in~\cite[Chapitre~V]{Bourbaki} and~\cite[Theorem~1]{Sjoden}, the Hardy field $H$ has a smallest Hardy field extension that is real closed and closed under exponentiation and antiderivatives (and hence under logarithms of positive elements) called the \textbf{Liouville closure} of $H$ and denoted $\operatorname{Li}(H)$.
That is, $\operatorname{Li}(H)$ is contained in any real closed Hardy field extension of $H$ closed under exponentiation and antiderivatives.
We say that $H$ is \textbf{Liouville closed} if $H=\operatorname{Li}(H)$.
For an eventually nonzero differentiable germ $f$ (not necessarily in $H$), we let $f^\dagger \coloneqq f'/f$ denote the \textbf{logarithmic derivative} of $f$.
If $H$ is Liouville closed (or just closed under logarithms), then for $f,g \in H^{>\R}$ with $f\sim g$, we have
\[
\log f -\log g = \log(f/g) \prec 1 \prec \log g,
\]
so $\log f \sim \log g$ and $f^\dagger \sim g^\dagger$.

The following proposition is due to Boshernitzan~\cite[Theorem~1.4]{Boshernitzan1986} for $c=0,1$; the argument below establishes it for every $c\leq1$ (the proof works for $c>1$ as well).

\begin{proposition}\label{prop:abel-hardian}
The germ of $T$ belongs to a Hardy field.
\end{proposition}
\begin{proof}
Put $H\coloneqq\operatorname{Li}(\R)$.
This Hardy field is Liouville closed and $\upo$-free, and the iterated logarithms are coinitial in $H^{>\R}$; see~\cite[Corollary~7.7]{ADHHardy}.
We will show that $A$ and $H$ satisfy the hypotheses of~\cite[Lemma~8.3]{ADHHardy}.
Fix $g \in H^{>\R}$; it suffices to show that $1\prec A\prec g$, that $\delta_g^r(A)\preceq 1$ for all $r\geq1$, where $\delta_g(y)\coloneqq(g')\inv y'$ and $\delta_g^r \coloneqq \delta_g^{\circ r}$, and that $A'$ is eventually nonzero with $(1/g)'\prec A^\dagger$.

Using that $L^{\circ n}(x)\sim\log^{\circ n}(x)$ by Facts~\ref{fact:germ-transfer} and~\ref{fact:L-log}, together with coinitiality of the iterated logarithms in $H^{>\R}$, we find $n$ such that $h\coloneqq L^{\circ n}(x)\prec g$.
Note that $h \in H$, as $H$ is closed under logarithms.
The Abel equation gives $A=A\circ h+n$, so $1\prec A\prec h\prec g$ by Lemma~\ref{lem:growth}\eqref{growth1}.
Let $\delta_g$ be the derivation above and let $\delta_h$ be the derivation $y\mapsto (h')\inv y'$, so $\delta_g=f\delta_h$, where $f\coloneqq h'/g'\prec1$.
For $r\geq1$, we have $\delta_h^r(A)= \delta_h^r(A\circ h+n) = A^{(r)}\circ h\prec 1$ by Lemma~\ref{lem:growth}\eqref{growth2}.
For $u\in H$, the chain rule gives
\[
(u\circ h^{\operatorname{inv}})'=\delta_h(u)\circ h^{\operatorname{inv}}.
\]
Thus $H\circ h^{\operatorname{inv}}$ is a Hardy field.
It has small derivation, so all derivatives of $f\circ h^{\operatorname{inv}}\prec1$ are bounded; equivalently, every $\delta_h^j(f)$ is bounded.
Expanding $(f\delta_h)^r$ therefore expresses $\delta_g^r(A)$ as a linear combination of $\delta_h(A),\ldots,\delta_h^r(A)$ with bounded coefficients, giving $\delta_g^r(A)\preceq1$.
Finally, $A'>0$ by~\eqref{eq:abel}, so using $A=A\circ h+n$, $A'=(A'\circ h)h'$, and Lemma~\ref{lem:growth}\eqref{growth1},\eqref{growth3}, we get
\[
\left|\frac{(1/h)'}{A^\dagger}\right|
=\frac{A\circ h+n}{h^2\,(A'\circ h)}\prec 1.
\]
Since $(1/g)'\prec(1/h)'$, we also have $(1/g)'\prec A^\dagger$.

By~\cite[Lemma~8.3]{ADHHardy}, $A$ belongs to a Hardy field.
Its inverse germ $T$ does as well by~\cite[Corollary~6.5]{Boshernitzan1981}.
\end{proof}

Following Boshernitzan~\cite{Boshernitzan1986}, Padgett~\cite[Lemma~2.6]{Padgett2022} studies the successive logarithmic derivatives of Kneser's real-analytic solution of $f(x+1)=\exp(f(x))$.
The next lemma is an analogue for any hardian transexponential $f$.

\begin{lemma}\label{lem:logapprox}
Let $f$ be hardian and transexponential and for each $r$, let $f^{\langle r \rangle}$ denote the $r$th iterated logarithmic derivative of $f$, so $f^{\langle 0\rangle} = f$ and $f^{\langle r+1\rangle} = (f^{\langle r \rangle})^\dagger$.
Then $\log f^{\langle r\rangle} \sim \log^{\circ (r+1)}(f)$.
In particular, $f^{\langle r \rangle}$ is transexponential.
\end{lemma}
\begin{proof}
Fix a Hardy field $H$ containing $f$; we may assume that $H$ contains $\R$ and is Liouville closed.
We prove the lemma by induction on $r$.
The case $r = 0$ is trivial so suppose it holds for a given $r$ and set $g \coloneqq \log f^{\langle r\rangle}\sim \log^{\circ(r+1)}(f)$.
Then $g$ is transexponential, so $\log g \succ x$ and $g^\dagger = (\log g)' \succ 1$, as $H$ is asymptotic.
Thus, $g' \succ g$; in particular $g'>g$ eventually as $(\log g)'>0$ eventually.
For $\epsilon \in \R^{>0}$, we have $g^{-\epsilon} \prec 1$, so $-\epsilon g' g^{-(1+\epsilon)}\prec 1$ and $g' \prec g^{1+\epsilon}$.
Thus $g<g'<g^{1+\epsilon}$ eventually, so $f^{\langle r+1\rangle}=g'>\R$, and applying logarithms yields $\log g<\log g'<(1+\epsilon)\log g$.
This holds for every real $\epsilon >0$, so $\log g' \sim \log g$.
Hence
\[
\log f^{\langle r+1\rangle} =\log g'\sim \log g\sim \log^{\circ(r+2)}(f).\qedhere
\]
\end{proof}

\subsection{Logarithmic scales}\label{subsec:scales}
In this subsection, we show that for $s>\R$, the iterated logarithms of $s$ can be approximated by logarithms of rational functions in $s$ and the derivatives $A^{(r)}(s)$.
Moreover, these approximations continue to hold after replacing each $A^{(r)}(s)$ with a sufficiently close element.
Throughout the subsection and in Section~\ref{sec:separated}, we only use analyticity of $A$ and the fact that $T$ is hardian and transexponential.
We do need Lemma~\ref{lem:growth}\eqref{growth1} and~\eqref{growth2}, but~\eqref{growth1} only uses that $T$ is transexponential, and~\eqref{growth2} follows from~\eqref{growth1} by differentiating, using that $A$ is hardian.

Let $z_1,z_2,\ldots$ be independent indeterminates over $\Q$.
Define polynomials $P_r,Q_r\in\Q[z_1,\ldots,z_r]$ recursively by $P_1\coloneqq 1$, $Q_1\coloneqq z_1$, and
\[
Q_{r+1}\coloneqq z_1P_rQ_r,\qquad P_{r+1}\coloneqq\sum_{j=1}^r(jz_j+z_{j+1}) (Q_r\partial_{z_j}P_r-P_r\partial_{z_j}Q_r).
\]
We will see in the proof of Lemma~\ref{lem:inverse-scales} that $P_r,Q_r\neq0$.
We put $E_r\coloneqq P_r/Q_r \in \Q(z_1,\ldots,z_r)$, so
\begin{equation}\label{eq:rational-scale-recursion}
E_1=\frac{1}{z_1},\qquad E_{r+1}=\frac{\sum_{j=1}^r(jz_j+z_{j+1})\partial_{z_j}E_r}{z_1E_r}.
\end{equation}
For $s>0$ and $j\geq1$, put $u_j(s)\coloneqq s^jA^{(j)}(s)$, and write $u(s)=(u_1(s),u_2(s),\ldots)$.

\begin{lemma}\label{lem:inverse-scales}
Let $r\geq1$, and let $s\in\sR$ be positive infinite.
Then
\[
\log E_r(u(s)) \sim \log^{\circ (r+1)}(s),\qquad P_r(u(s)),Q_r(u(s))\succ s\inv.
\]
\end{lemma}
\begin{proof}
The function $T$ is hardian by Proposition~\ref{prop:abel-hardian} and transexponential by Lemma~\ref{lem:transexp}, so Lemma~\ref{lem:logapprox} holds with $f = T$.
As in this lemma, we let $T^{\langle r\rangle}$ denote the $r$th iterated logarithmic derivative of $T$, so each $T^{\langle r\rangle}$ is transexponential.
We first show by induction on $r\geq1$ that the germs $P_r\circ u$ and $Q_r\circ u$ are eventually positive and that $E_r\circ u=T^{\langle r\rangle}\circ A$.
For $r=1$, we have $P_1=1$ and $(Q_1\circ u)(x)=xA'(x)>0$, and as $T(A(x))=x$ and $T'(A(x))=1/A'(x)$,
\[
E_1(u(x))=\frac{1}{xA'(x)}=\frac{T'(A(x))}{T(A(x))}=T^\dagger(A(x)).
\]
Suppose the claim holds for $r\geq1$.
As $Q_{r+1}=Q_1P_rQ_r$, the germ $Q_{r+1}\circ u$ is eventually positive.
Since $u_j'(x)=x\inv\bigl(ju_j(x)+u_{j+1}(x)\bigr)$, the chain rule and~\eqref{eq:rational-scale-recursion} give
\[
(E_r\circ u)'=x\inv\sum_{j=1}^r(ju_j+u_{j+1})\,(\partial_{z_j}E_r)\circ u=A'\cdot(E_{r+1}\circ u)\,(E_r\circ u).
\]
By the induction hypothesis, $(E_r\circ u)'=(T^{\langle r\rangle}\circ A)'=A'\cdot\bigl((T^{\langle r\rangle})'\circ A\bigr)$, so
\[
E_{r+1}\circ u=\frac{(T^{\langle r\rangle})'\circ A}{T^{\langle r\rangle}\circ A}=T^{\langle r+1\rangle}\circ A.
\]
As $T^{\langle r+1\rangle}$ is transexponential and $A(x)\to+\infty$, this germ is eventually positive, so $P_{r+1}\circ u=(E_{r+1}\circ u)(Q_{r+1}\circ u)$ is eventually positive as well.
By transfer, $P_r(u(s)),Q_r(u(s))>0$ and $E_r(u(s))=T^{\langle r\rangle}(A(s))$ for every $r\geq1$, and $T^{\langle r\rangle}(A(s))>\R$ as $T^{\langle r\rangle}$ is transexponential and $A(s)>\R$.
Using this claim, Lemma~\ref{lem:logapprox}, and Fact~\ref{fact:germ-transfer} at the positive infinite element $A(s)$, we get
\[
\log E_r(u(s)) = \log T^{\langle r\rangle}(A(s))\sim \log^{\circ(r+1)}\bigl(T(A(s))\bigr)=\log^{\circ(r+1)}(s),
\]
as desired.

Now we turn to the bounds on $P_r(u(s))$ and $Q_r(u(s))$.
We will show that
\[
\log P_r(u(s)),\log Q_r(u(s)) \prec \log s
\]
for each $r\geq 1$.
The bound follows, since $\log P_r(u(s))\prec\log s$ gives $\log P_r(u(s))\geq-\tfrac12\log s$, that is, $P_r(u(s))\geq s^{-1/2}\succ s\inv$; likewise for $Q_r$.
Note that $\log E_r(u(s)) \sim \log^{\circ(r+1)}(s) \prec \log s$.
We have
\[
\log Q_1(u(s)) = -\log E_1(u(s)) \prec \log s.
\]
If $\log Q_r(u(s))\prec \log s$, then
\[
\log P_r(u(s)) = \log E_r(u(s))+ \log Q_r(u(s))\prec \log s.
\]
Finally, if $\log P_r(u(s)),\log Q_r(u(s)) \prec \log s$, then as $Q_{r+1} = Q_1P_rQ_r$, we have
\[
\log Q_{r+1}(u(s)) = \log Q_1(u(s))+\log P_r(u(s))+\log Q_r(u(s))\prec \log s.\qedhere
\]
\end{proof}

\begin{corollary}\label{cor:approx-jets}
Let $s\in\sR$ be positive infinite, let $d\geq1$, and let $a_1,\ldots,a_d\in\sR$ with
\[
a_j-A^{(j)}(s)\prec s^{-j-1}\quad (1\leq j\leq d).
\]
Then for $r \in \{1,\ldots,d\}$, there is $e_r \in \Q(s,a_1,a_2,\ldots,a_d)$ with $e_r>\R$ and $\log e_r \sim \log^{\circ(r+1)}(s)$.
\end{corollary}
\begin{proof}
Put
\[
u\coloneqq \bigl(u_1(s),\ldots,u_d(s)\bigr)= \bigl(sA'(s),s^2A''(s),\ldots,s^dA^{(d)}(s)\bigr),\qquad \widetilde{u}\coloneqq \bigl(sa_1,s^2a_2,\ldots,s^da_d\bigr).
\]
By Lemma~\ref{lem:growth}\eqref{growth2}, $u_j\prec1$, and by assumption $\widetilde u_j-u_j\prec s\inv$; in particular, $u$ and $\widetilde u$ are bounded.
For a polynomial $P$ over $\Q$, the difference $P(\widetilde u)-P(u)$ is a sum of terms $(\widetilde u_i-u_i)G_i$, where each $G_i \in \Q[u,\widetilde u]$ is bounded, so $P(\widetilde u)-P(u)\prec s\inv$.
By Lemma~\ref{lem:inverse-scales},
\[
\log E_r(u)\sim\log^{\circ(r+1)}(s),\qquad P_r(u),Q_r(u)\succ s\inv.
\]
It follows that $P_r(\widetilde u)\sim P_r(u)$ and $Q_r(\widetilde u)\sim Q_r(u)$, so $e_r \coloneqq E_r(\widetilde u) \sim E_r(u)>\R$.
Thus we have
\[
\log e_r \sim \log E_r(u) \sim \log^{\circ(r+1)}(s).\qedhere
\]
\end{proof}

\section{Logarithmically separated regular zeros}\label{sec:separated}

A tuple $s\in\sR^m$ is \textbf{logarithmically separated} if $s$ is positive infinite and $\log^{\circ k}(s_i)-\log^{\circ k'}(s_j)$ is infinite for all $1\leq i\ne j\leq m$ and all $k,k'\in\N$.
We call a regular zero $(s,w,y)$ of a system \textbf{logarithmically separated} if $s$ is.

Recall that a \emph{base system} is a system with components in $\cB_0$, so $\PP(m,0)$ asserts that any base system with $m$ unbounded coordinates has only finitely many regular zeros.
The main result in this section is the following proposition:

\begin{proposition}\label{prop:separated}
If $F$ is a base system with $m\geq1$ unbounded coordinates, then $F$ has no logarithmically separated regular zero in $\sR^\nu$.
\end{proposition}

In the next section, we will see that if our unbounded coordinates are not logarithmically separated, we may combine some of them and invoke our induction hypothesis.

We prove Proposition~\ref{prop:separated} by playing two bounds on the rank of a logarithmically separated regular zero against each other.
The upper bound is a straightforward calculation.
For the lower bound, we need to use the coefficients obtained by applying Hermite interpolation to the function $A$; see Proposition~\ref{prop:hermite} below.

\subsection{Hermite interpolation}\label{subsec:hermite}

Throughout this subsection, fix $k,N\geq 1$ and put $d\coloneqq Nk-1$.
For a tuple $b = (b_1,\ldots,b_k) \in \R^k$, we set
\[
b^*\coloneqq (\underbrace{b_1,\ldots,b_1}_{N},\ldots, \underbrace{b_k,\ldots,b_k}_{N}) \in \R^{d+1},
\]
so $b^*$ lists each node $b_\ell$ exactly $N$ times, in this fixed order.

Let $I \subseteq \R$ be an open interval and suppose $b \in I^k$.
Then for every $g \in C^d(I)$, there is a unique polynomial $P$ of degree at most $d$ such that $P^{(r)}(b_\ell) = g^{(r)}(b_\ell)$ for each $\ell\leq k$ and each $r$ less than the number of times $b_\ell$ appears as a component in the tuple $b^*$.
For $n\leq d$, put
\[
\omega_n(z)\coloneqq \prod_{j=1}^n(z-b^*_j) \in \R[z].
\]
Then $\omega_0,\ldots,\omega_d$ form a basis of the polynomials of degree at most $d$, so we can write
\[
P(z) = \sum_{n=0}^dg[b_1^*,\ldots,b_{n+1}^*] \omega_n(z)
\]
with unique coefficients $g[b_1^*,\ldots,b_{n+1}^*]\in\R$.
This polynomial is called the \textbf{Hermite interpolant} of $g$ at $b^*$, and the coefficient $g[b_1^*,\ldots,b_{n+1}^*]$ is called the \textbf{divided difference} of $g$ at $(b_1^*,\ldots,b_{n+1}^*)$.
This coincides with other definitions of the divided difference of $g$; see~\cite[Section~7]{deBoor}.

For $n\leq d$, let $\Delta_n = \bigl\{(t_1,\ldots,t_{n+1})\in[0,1]^{n+1}:\sum_{j= 1}^{n+1} t_j = 1\bigr\}$ denote the standard $n$-simplex.
The following is the Hermite--Genocchi formula; see~\cite[Section~9]{deBoor}:
\begin{equation}\label{eq:Hermite-Genocchi}
g[b^*_1,\ldots,b^*_{n+1}] = \int_{\Delta_n}g^{(n)}(t_1b^*_1+\cdots + t_{n+1}b^*_{n+1})dt_1\cdots dt_n.
\end{equation}
Note that the integral is taken over the image of $\Delta_n$ in $\R^n$ under the projection map $\R^{n+1}\to\R^n$, with respect to the variables $t_1,\ldots,t_n$.
In particular, $\int_{\Delta_n}1\,dt_1\cdots dt_n = 1/n!$.
Moreover, $g[b_1^*] = g(b_1^*)$.
We now apply these tools to our function $A$.

\begin{proposition}\label{prop:hermite}
Let $M>0$, put $X_0\coloneqq M+2$ and $J \coloneqq (-M-1,M+1)$.
For $s>X_0$ and $b \in J^k$, let $P_{s,b}$ be the Hermite interpolant of the function $z\mapsto A(s+z)$ at $b^*$ and set $a_j(s,b) \coloneqq P^{(j)}_{s,b}(0)$ for each $j\leq d$.
Then each $a_j$ is smooth on $(X_0,\infty) \times J^k$ and for $\ell \leq k$ and $r<N$, we have
\begin{equation}\label{eq:hermite}
A^{(r)}(s+b_\ell) = \sum_{j=r}^da_j(s,b)\frac{b_\ell^{j-r}}{(j-r)!}.
\end{equation}
Moreover, for $(s,b) \in \sR^{1+k}$ with $s>\R$ and each $|b_\ell|\leq M$, we have $a_r(s,b)- A^{(r)}(s)\prec s^{-d-1}$ for each $r\leq d$.
\end{proposition}
\begin{proof}
Set $f_s(z) \coloneqq A(s+z)$, so $f_s$ is smooth on $(-s,\infty)$ and for $s>X_0$, we have
\[
P_{s,b}(z) = \sum_{n=0}^df_s[b_1^*,\ldots,b_{n+1}^*]\omega_n(z).
\]
As $P_{s,b}$ has degree at most $d$, Taylor's formula gives $P_{s,b} (z) = \sum_{j\leq d}a_j(s,b)z^{j}/j!$, so~\eqref{eq:hermite} follows by the defining property of the Hermite interpolant and differentiation.

We still need to establish smoothness of the functions $a_j$.
As the coefficients of each $\omega_n$ are polynomial in $b$, it is enough to show that $f_s[b_1^*,\ldots,b_{n+1}^*]$ is smooth in $s,b$ for each $n\leq d$.
This is true for $n = 0$, as $f_s[b_1^*] = f_s(b_1^*) = A(s+b_1^*)$, so we assume $n\geq 1$.
Then~\eqref{eq:Hermite-Genocchi} gives
\[
f_s[b^*_1,\ldots,b^*_{n+1}] =\int_{\Delta_n}A^{(n)}(s+t_1b_1^*+\cdots +t_{n+1}b_{n+1}^*)dt_1\cdots dt_n.
\]
For $(s,b,t)$ in the set $(X_0,\infty) \times J^k \times \Delta_n$, we have $s+\sum_{j=1}^{n+1}t_jb^*_j>s-(M+1)>1$, so the integrand is a smooth function of $(s,b,t)$.
As $\Delta_n$ is compact, differentiation under the integral sign shows that $f_s[b^*_1,\ldots,b^*_{n+1}]$ is a smooth function of $(s,b)$ on $(X_0,\infty) \times J^k$.

Now we turn to the asymptotics.
First let $(s,b) \in \R^{1+k}$ range over $(X_0,\infty) \times [-M,M]^k$.
We let $F_s(z) \coloneqq \sum_{j=0}^dA^{(j)}(s)z^j/j!$ be the order $d$ Taylor polynomial of $f_s$ at $0$, and we let $R_s(z) \coloneqq f_s(z) - F_s(z)$ be its Taylor remainder.
As $F_s$ has degree at most $d$, it is its own Hermite interpolant at $b^*$, so linearity of Hermite interpolation gives
\[
P_{s,b}(z) - F_s(z) = \sum_{n=0}^dR_s[b_1^*,\ldots,b_{n+1}^*]\omega_n(z).
\]
We now compare coefficients:\ on the left, the coefficient of $z^r$ is $\bigl(a_r(s,b)- A^{(r)}(s)\bigr)/r!$, and on the right, the coefficient of $z^r$ in $\omega_n$ is bounded in absolute value by $\binom{n}{r}M^{n-r}$, so
\[
\left|a_r(s,b)- A^{(r)}(s)\right|\leq r!\sum_{n=r}^d\binom{n}{r}M^{n-r}\bigl|R_s[b_1^*,\ldots,b_{n+1}^*]\bigr|.
\]
Put $\mu(s)\coloneqq\max_{|u|\leq M}\left|A^{(d+1)}(s+u)\right|$.
We have
\[
\bigl|R_s[b_1^*,\ldots,b_{n+1}^*]\bigr|\leq \frac{1}{n!}\sup_{|z|\leq M}\left|R_s^{(n)}(z)\right|\leq \frac{M^{d-n+1}}{n!(d-n+1)!}\,\mu(s),
\]
where the first inequality uses~\eqref{eq:Hermite-Genocchi} and the second uses that $R_s^{(n)}$ is the order $d-n$ Taylor remainder of $A^{(n)}$ at $s$.
Thus there is a real $C>0$, independent of $s$ and $b$, with
\[
\left|a_r(s,b)- A^{(r)}(s)\right|\leq C\mu(s).
\]
Now let $(s,b) \in \sR^{1+k}$ with $s>\R$ and each $|b_\ell|\leq M$.
We still have $|a_r(s,b)- A^{(r)}(s)|\leq C\mu(s)$ where $\mu(s)=|A^{(d+1)}(s+u)|$ for some $u \in \sR$ with $|u|\leq M$ by transfer.
Then $s+u \asymp s$, so Lemma~\ref{lem:growth}\eqref{growth2} gives $\mu(s)\prec (s+u)^{-d-1}\asymp s^{-d-1}$, as desired.
\end{proof}

\subsection{Logarithmic separation}\label{subsec:separation}
Let $\sR_{\an}$ denote the reduct of $\sR$ to the language of $\R_{\an}$, so $\sR_{\an}$ is an elementary extension of $\R_{\an}$ by {\L}o\'s's theorem.
We let $\dcl_{\an}$ denote the definable closure in $\sR_{\an}$.
Then for $B \subseteq \sR$, $\dcl_{\an}(B)$ is an elementary substructure of $\sR_{\an}$, as $\operatorname{Th}(\R_{\an})$ has definable Skolem functions~\cite[Proposition~6.1.2]{vdDbook}.
Definable closure satisfies exchange~\cite[Theorem~4.1]{PS86}, and for a finite tuple $\xi \in \sR^k$, we let $\rk_{\an}(\xi)$ be the associated rank, so $\rk_{\an}(\xi)$ is the length of the smallest subtuple $\xi'$ of $\xi$ such that each coordinate of $\xi$ lies in $\dcl_{\an}(\xi')$.
Note that if $\xi$ lies in a set $D\subseteq \sR^k$ that is definable in $\sR_{\an}$ without parameters (equivalently, with real parameters), then $\rk_{\an}(\xi) \leq \dim D$.

We continue to interpret $A$, $L$, and so on in the ultrapower $\sR$, but these maps are not definable in $\sR_{\an}$.
The following is a consequence of the Wilkie inequality for $\operatorname{Th}(\R_{\an})$, see~\cite{vdD97,DMM}, but we give an elementary proof using polynomial boundedness of $\R_{\an}$~\cite{vdD86}, which holds uniformly in definable families, and so for arbitrary models of $\operatorname{Th}(\R_{\an})$~\cite[Proposition~5.2]{Mil94B}.

\begin{lemma}\label{lem:independent-scales}
Let $k\geq1$, and let $f_1,\ldots,f_k\in\sR$ be positive infinite with $\log f_i\not\asymp\log f_j$ for $i\ne j$.
Then $\operatorname{rk}_{\an}(f_1,\ldots,f_k)=k$.
\end{lemma}
\begin{proof}
Let $K$ be an elementary substructure of $\sR_{\an}$, and let $t\in\sR$ with $t>K$.
Every $b\in\operatorname{dcl}_{\an}(K,t)$ is of the form $g(t)$ for a total unary function $g$ definable over $K$.
Polynomial boundedness yields $n$ such that $|g(x)|<x^n$ for all sufficiently large $x \in K$.
Then $|g(t)|<t^n$ as well, so the powers of $t$ are cofinal in $\dcl_{\an}(K,t)$.

After reordering, $\log f_1\prec\cdots\prec\log f_k$, so $f_{j+1}>f_j^n$ for every $j<k$ and every $n\geq1$.
Then the preceding observation and induction give that $f_{j+1}>\dcl_{\an}(f_1,\ldots,f_j)$ for each $j<k$, so $\rk_{\an}(f_1,\ldots,f_k) = k$.
\end{proof}

We apply this lemma to logarithmically separated tuples.

\begin{lemma}\label{lem:separated-scales}
Let $m\geq1$, let $s\in\sR^m$ be logarithmically separated, let $d_1,\ldots,d_m\in\N$, and let $a=(a_{i,r})_{1\leq i\leq m,\, r\leq d_i}$ satisfy
\[
a_{i,0} = A(s_i),\qquad
a_{i,r}-A^{(r)}(s_i)\prec s_i^{-d_i-1}\quad(1\leq r\leq d_i).
\]
Then
\[
\operatorname{rk}_{\an}(s_i,a_{i,r}:1\leq i\leq m,\ r\leq d_i) \geq m+\sum_id_i+1.
\]
\end{lemma}
\begin{proof}
Let $i \in \{1,\ldots,m\}$.
For each $r$, we put $\lambda_{i,r}\coloneqq\log^{\circ(r+1)}(s_i)$, so $\lambda_{i,r}$ is positive infinite.
For $r\in \{1,\ldots,d_i\}$, we have $a_{i,r}-A^{(r)}(s_i) \prec s_i^{-d_i-1}\preceq s_i^{-r-1}$, so Corollary~\ref{cor:approx-jets} gives a positive infinite element $e_{i,r} \in \Q(s_i,a_{i,1},\ldots,a_{i,d_i})$ with $\log e_{i,r}\sim\lambda_{i,r}$.
We also set $e_{i,0} \coloneqq s_i$, so $\log e_{i,0} = \lambda_{i,0}$.
These elements $e_{i,r}$ all lie in $\dcl_{\an}(s_i,a_{i,r}:1\leq i\leq m,\ r\leq d_i)$.
Now take $i_0$ with $s_{i_0}\leq s_i$ for all $i$, so $A(s_{i_0})$ is also positive infinite.
We will show that the logarithms of the $e_{i,r}$ and $A(s_{i_0})$ belong to distinct $\asymp$-classes; by Lemma~\ref{lem:independent-scales}, this is enough to prove the lemma.

Since $\log e_{i,r}\sim\lambda_{i,r}$, it suffices to show that $\lambda_{i,r}\not\asymp\lambda_{j,r'}$ for distinct pairs $(i,r),(j,r')$ with $1\leq i,j\leq m$, $r\leq d_i$, $r'\leq d_j$, and that $\log A(s_{i_0})\prec\lambda_{i,r}$ for all such $(i,r)$.
To compare the $\lambda_{i,r}$, fix $(i,r)\ne(j,r')$.
We have
\[
\log(\lambda_{i,r}/\lambda_{j,r'}) = \log^{\circ(r+2)}(s_i)-\log^{\circ(r'+2)}(s_j).
\]
We claim that the right side is infinite.
When $i\ne j$, this holds as $s$ is logarithmically separated.
When $i=j$, we may assume that $r<r'$, and the claim follows from the fact that $t-\log^{\circ k}(t)\sim t$ for all positive infinite $t$ and all $k\geq 1$.
Hence $\lambda_{i,r}\not\asymp\lambda_{j,r'}$.
Now we show that $\log A(s_{i_0}) \prec \lambda_{i,r}$ for $i \in \{1,\ldots,m\}$ and $r\leq d_i$.
Let $d\coloneqq\max_id_i$, so $A(s_{i_0})<\log^{\circ(d+1)}(s_{i_0})$ by Lemma~\ref{lem:growth}\eqref{growth1}.
Then by our choice of $i_0$, we have
\[
0<\log A(s_{i_0})< \log^{\circ(d+2)}(s_{i_0}) \leq \log^{\circ(d+2)}(s_i) \prec \log^{\circ(r+1)}(s_i) = \lambda_{i,r}.\qedhere
\]
\end{proof}

Fix an $(m,p,n)$-configuration $\cC$ with $m\geq1$ and domain $\Omega$ as in Definition~\ref{def:configuration}, put $\nu=m+p+n$, and fix a base $\cC$-system $F$.
Fix representations of $F_1,\ldots,F_\nu$ as polynomials over $\cA(U)$ in the generators~\eqref{eq:base-generators}.
For each $i$, let $b_{i,1},\ldots,b_{i,k_i}$ enumerate the offsets of $s_i$.
We may assume that some offset $b_{i,\ell}$ is zero for each $i$, adding it to the list if necessary, so in particular $k_i>0$.
For $w\in U$, put $b_i(w)\coloneqq(b_{i,1}(w),\ldots,b_{i,k_i}(w))$.
Fix $N\geq1$ such that only derivatives $A^{(r)}$ with $r<N$ occur in the fixed representations, and set $d_i\coloneqq Nk_i-1$.

\begin{lemma}\label{lem:hermite-coordinates}
There are a real number $X_0>1$ and smooth functions $a_{i,r}\colon(X_0,\infty)\times U\to\R$ for $1\leq i\leq m$ and $r\leq d_i$ such that
\[
A^{(r)}\bigl(s_i+b_{i,\ell}(w)\bigr)=\sum_{j=r}^{d_i}a_{i,j}(s_i,w)\frac{b_{i,\ell}(w)^{j-r}}{(j-r)!}
\]
for all $(s_i,w)\in(X_0,\infty)\times U$, $\ell\leq k_i$, and $r<N$.
Moreover, for $(s_i,w) \in \sR \times {}^*U$ with $s_i>\R$, we have
\[
a_{i,0}(s_i,w) = A(s_i),\qquad a_{i,r}(s_i,w)-A^{(r)}(s_i)\prec s_i^{-d_i-1}\quad (1\leq r \leq d_i).
\]
\end{lemma}
\begin{proof}
Choose a real $M>0$ with $|b_{i,\ell}(w)|\leq M$ for all $i\leq m$, $\ell\leq k_i$, and $w\in\overline U$.
Let $X_0\coloneqq M+2$ and $J\coloneqq (-M-1,M+1)$, as in Proposition~\ref{prop:hermite}.
Put $a_{i,j}(s_i,w)\coloneqq a_j(s_i,b_i(w))$, where $a_j$ is as in Proposition~\ref{prop:hermite} (with $k=k_i$ and our fixed $N$, so $d=d_i$).
These functions are smooth on $(X_0,\infty)\times U$, as $b_i\colon U\to J^{k_i}$ is analytic and $a_j$ is smooth on $(X_0,\infty)\times J^{k_i}$.
Then the first equation follows from~\eqref{eq:hermite} in Proposition~\ref{prop:hermite}, the identity $a_{i,0}(s_i,w) = A(s_i)$ follows by choosing $\ell$ with $b_{i,\ell} = 0$, and the bounds on $a_{i,r}(s_i,w)-A^{(r)}(s_i)$ follow from the second part of Proposition~\ref{prop:hermite}.
\end{proof}

\begin{proof}[Proof of Proposition~\ref{prop:separated}]
We show that the system $F$ has no logarithmically separated regular zero.
Let $X_0>1$ and the functions $a_{i,r}$ be as in Lemma~\ref{lem:hermite-coordinates}.
Put $S\coloneqq p+2m+\sum_id_i+n \in \N$, set $\Omega'\coloneqq\{(s,w,y)\in\Omega:s_i>X_0\text{ for all }i\}$, and define $\iota\colon\Omega'\to U\times\R^{S-p}$ by
\[
\iota(s,w,y)\coloneqq\bigl(w,s,(a_{i,r}(s_i,w))_{1\leq i\leq m,\,r\leq d_i},y\bigr).
\]
Let $u = (u_{i,r})_{1\leq i\leq m,\, r\leq d_i}$ be a tuple of variables.
Then by Lemma~\ref{lem:hermite-coordinates}, there is a map $P(w,s,u,y)\in \cA(U)[s,u,y]^\nu$ with $F(z) = P(\iota(z))$ for $z \in \Omega'$.
Explicitly, we obtain $P$ from $F$ by representing $F$ in terms of the generators~\eqref{eq:base-generators} and replacing each term $A^{(r)}\bigl(s_i+b_{i,\ell}(w)\bigr)$ with the sum $\sum_{j=r}^{d_i}u_{i,j}\frac{b_{i,\ell}(w)^{j-r}}{(j-r)!}$.

As each function in $\cA(U)$ is the composition of a restricted analytic function with an affine map, the map $P$ is $\R_{\an}$-definable on $U \times \R^{S-p}$.
Set $Z\coloneqq Z_{\reg}(P)\subseteq U\times\R^{S-p}$, so $Z$ is $\R_{\an}$-definable of dimension at most $S-\nu$.
For $z \in Z_{\reg}(F) \cap \Omega'$, we have
\[
P(\iota(z)) = 0,\qquad \rank DP(\iota(z))D\iota(z) = \rank DF(z) = \nu,
\]
so $\iota( Z_{\reg}(F) \cap \Omega') \subseteq Z$.

Suppose now that $(s,w,y)\in\sR^\nu$ is a logarithmically separated regular zero of $F$.
Then $(s,w,y)\in{}^*\Omega'$, since each $s_i$ is positive infinite, so $\zeta\coloneqq\iota(s,w,y)\in {}^*Z$ and thus
\[
\operatorname{rk}_{\an}(\zeta)\leq \dim Z\leq S-\nu=m+\sum_id_i.
\]
On the other hand, Lemmas~\ref{lem:separated-scales} and~\ref{lem:hermite-coordinates} give
\[
\operatorname{rk}_{\an}(\zeta) = \operatorname{rk}_{\an}\bigl(\iota(s,w,y)\bigr) \geq\operatorname{rk}_{\an}\bigl(s_i,a_{i,r}(s_i,w):1\leq i\leq m,\ r\leq d_i\bigr)\geq m+\sum_id_i+1,
\]
a contradiction.
\end{proof}

\section{The proof of \texorpdfstring{$\PP(m,q)$}{P(m,q)}}\label{sec:regular}

In this section, we complete the proof of Theorem~\ref{thm:regular}.
By Propositions~\ref{prop:base-case} and~\ref{prop:exp}, it remains to prove $\PP(m,0)$ for $m\geq 1$, assuming $\PP(m',q)$ for $m'<m$ and $q$ arbitrary.
Our strategy relies on the following basic property of the ultrapower:

\begin{fact}\label{fact:transfer-basics}
Let $D\subseteq\R^N$.
Then $D$ is finite if and only if every element of ${}^*D$ is standard.
\end{fact}

Thus, a base system $F$ has infinitely many regular zeros if and only if it has a nonstandard regular zero in $\sR^\nu$.
Using the induction hypothesis, we can show that each unbounded coordinate of such a zero is positive infinite.
If these unbounded coordinates are logarithmically separated, we can invoke Proposition~\ref{prop:separated}.
Otherwise, we show that we can merge unbounded coordinates, reducing this case of $\PP(m,0)$ to $\PP(m-1,q)$ for some $q$.

Until the proof of Theorem~\ref{thm:regular} at the end of this section, we fix an $(m,p,n)$-configuration $\cC$ as in Definition~\ref{def:configuration} with domain $\Omega\subseteq\R^\nu$ and exponential closure algebra $\cB_\infty$.
We also fix a $\cC$-system $F$.
We assume that $m\geq1$, and we do not assume that $F$ is a base system.

When we work with a second configuration $\cC' = (m',p',n',U',(b'_{i,\ell}),R',\epsilon')$, we write $\Omega'$ for its domain and $\cB'_0$ and $\cB'_\infty$ for its base algebra and exponential closure algebra.
We will also write $(t,v,z)$ for its unbounded, bounded, and auxiliary coordinates.
Given a smooth map $\pi\colon\Omega'\to\Omega$ and a set $Z\subseteq\Omega'$, we say that a function $f\colon\Omega\to\R$ \textbf{pulls back} to a function $\widetilde f\colon\Omega'\to\R$ along $\pi|_Z$ if $(f\circ\pi)|_Z=\widetilde f|_Z$.

We will need to make three types of changes of variables.
\emph{Lifting} replaces an unbounded coordinate $s_i$ with a new unbounded coordinate $L(s_i)$; this leaves the number of unbounded coordinates unchanged, and the Abel equation together with Lemma~\ref{lem:shift-derivatives} allows us to rewrite the shifted derivatives of $A$ at $s_i$ in terms of shifted derivatives at $L(s_i)$.
\emph{Merging} replaces $s_i$ by $s_j+u$ with a new bounded coordinate $u$, and \emph{bounding} turns an unbounded coordinate that stays below a fixed bound into a bounded coordinate; both lower the number of unbounded coordinates by one.
Given a permutation $\sigma$ of $\{1,\ldots,m\}$, permuting the unbounded coordinates together with their offsets according to $\sigma$ gives a configuration $\cC^\sigma$, and composing $F$ with the corresponding permutation of coordinates gives a $\cC^\sigma$-system $F^\sigma$ whose regular zeros are in bijection with those of $F$.
Thus, we state these changes of variables only for the last unbounded coordinates.
The next lemma provides a general framework for these changes of variables.

\begin{lemma}\label{lem:change-variables}
Let $k\in\N$ and let $\cC'$ be an $(m',p',n')$-configuration with $m'+p'+n'=\nu+k$, domain $\Omega'$, and exponential closure algebra $\cB'_\infty$.
Assume:
\begin{enumerate}
\item\label{change-variables1} $G\colon\Omega'\to\R^k$ is a map with components in $\cB'_\infty$ whose zeros are all regular;
\item\label{change-variables2} $\pi\colon\Omega'\to\Omega$ is a smooth map such that $\pi|_{Z_{\reg}(G)}$ is a diffeomorphism onto an open set $O\subseteq\Omega$;
\item\label{change-variables3} every $g$ that is either an element of $\cA(U)$ or one of the generators of $\cB_0$ over $\cA(U)$ in~\eqref{eq:base-generators} pulls back along $\pi|_{Z_{\reg}(G)}$ to a function in $\cB'_\infty$.
\end{enumerate}
Then there is a $\cC'$-system $F'$ such that $\pi$ restricts to a bijection
\[
Z_{\reg}(F')\to Z_{\reg}(F)\cap O.
\]
\end{lemma}
\begin{proof}
Let $Z\coloneqq Z_{\reg}(G)$, and let $\cS$ be the set of $f\in\cB_\infty$ that pull back along $\pi|_Z$ to a function in $\cB'_\infty$.
Then $\cS$ is a subalgebra of $C^\omega(\Omega)$, it contains $\cB_0$ by~\eqref{change-variables3}, and it is closed under exponentiation, as $e^f$ pulls back to $e^{\widetilde f}$ along $\pi|_Z$ whenever $f$ pulls back to $\widetilde f$ along $\pi|_Z$.
Hence $\cS=\cB_\infty$ by Lemma~\ref{lem:exp-closure}.
In particular, each $F_i$ pulls back along $\pi|_Z$ to some $\widetilde F_i\in\cB'_\infty$.
Put $\widetilde F\coloneqq(\widetilde F_1,\ldots,\widetilde F_\nu)$ and $F'\coloneqq(\widetilde F,G)$, so $F'$ is a $\cC'$-system.
Then~\eqref{change-variables1}, \eqref{change-variables2} and Lemma~\ref{lem:regularity-operations} give that $\pi$ restricts to a bijection $Z_{\reg}(F')\to Z_{\reg}(F)\cap O$.
\end{proof}

\begin{lemma}[Lifting]\label{lem:lift}
Let $R'\geq\max(R,1)$ be such that $3|b_{m,\ell}(w)|\leq e^{R'}$ for all $w\in\overline U$ and $\ell\in\{1,\ldots,k_m\}$, and put $\epsilon'\coloneqq\min(\epsilon,1/2)$.
Let $\cC'$ be the $(m,p+k_m,n)$-configuration with box $U'\coloneqq U\times(-1/2,1/2)^{k_m}$, bound $R'$, margin $\epsilon'$, and offsets
\[
b'_{m,\ell}(v)\coloneqq v_{p+\ell}\quad(\ell\leq k_m),\qquad b'_{i,\ell}(v)\coloneqq b_{i,\ell}(v_1,\ldots,v_p)\quad(i<m,\ \ell\leq k_i).
\]
Define $\pi\colon\Omega'\to\Omega$ by
\[
\pi(t,v,z)\coloneqq (t_1,\ldots,t_{m-1},\E(t_m),v_1,\ldots,v_p,z).
\]
Then there is a $\cC'$-system $F'$ such that $\pi$ restricts to a bijection
\[
Z_{\reg}(F')\to \{(s,w,y)\in Z_{\reg}(F):s_m>\E(R'), s_i>R'\text{ for }i<m\}.
\]
\end{lemma}
\begin{proof}
The margin condition~\eqref{eq:margin} holds for $\cC'$ because $R'+v_{p+\ell} \geq 1/2\geq \epsilon'$ and $R'+b_{i,\ell}(v_1,\ldots,v_p)\geq \epsilon\geq \epsilon'$ on $\overline{U'}$.
Thus, $\cC'$ is indeed a configuration.
Since $\E(t)>t$ for $t>0$, the map $\pi$ takes values in $\Omega$.
Define $G=(G_1,\ldots,G_{k_m})\colon\Omega'\to\R^{k_m}$ by
\[
G_\ell(t,v,z)\coloneqq e^{t_m+v_{p+\ell}}-e^{t_m}-b_{m,\ell}(v_1,\ldots,v_p) =\E(t_m+v_{p+\ell})-\E(t_m)-b_{m,\ell}(v_1,\ldots,v_p)
\]
for each $\ell \leq k_m$.
As the functions $t_m, t_m+v_{p+\ell}$, and $b_{m,\ell}(v_1,\ldots,v_p)$ belong to $\cB'_0$, Lemma~\ref{lem:exp-closure} gives $G_\ell\in\cB'_\infty$.
We verify the hypotheses of Lemma~\ref{lem:change-variables}.

\eqref{change-variables1} At every point of $\Omega'$, the matrix $D_{(v_{p+1},\ldots,v_{p+k_m})}G$ is diagonal with nonzero entry $e^{t_m+v_{p+\ell}}$ in the $\ell$th position, so $DG$ has rank $k_m$ and every zero of $G$ is regular.

\eqref{change-variables2} Let $Z\coloneqq Z_{\reg}(G)$ and $(t,v,z) \in Z$.
For each $\ell \leq k_m$, solving the equation $G_\ell(t,v,z) = 0$ for $v_{p+\ell}$ gives
\[
v_{p+\ell} = \log\bigl(1+b_{m,\ell}(v_1,\ldots,v_p)e^{-t_m}\bigr).
\]
Our choice of $R'$ ensures that $|b_{m,\ell}(v_1,\ldots,v_p)e^{-t_m}|<1/3$, so $|v_{p+\ell}|<|\log(2/3)|<1/2$.
Thus, $Z$ is the graph of a smooth map $(R',\infty)^m\times U\times \R^n \to (-1/2,1/2)^{k_m}$ and $\pi|_Z$ is the composition of the projection map onto $(t,v_1,\ldots,v_p,z)$ and the map $t_m \mapsto \E(t_m)$.
In particular $\pi|_Z$ is a diffeomorphism onto the open set
\[
O\coloneqq\{(s,w,y)\in\Omega:s_m>\E(R'),\ s_i>R'\text{ for }i<m\}.
\]

\eqref{change-variables3} Each function $h(w) \in \cA(U)$ pulls back along $\pi|_Z$ to the function $v \mapsto h(v_1,\ldots,v_p)\in \cA(U')$, the auxiliary coordinates $y_j$ pull back to $z_j$, and the unbounded coordinates $s_i$ for $i<m$ pull back to $t_i$.
The functions $A^{(r)}(s_i+b_{i,\ell}(w))$ for $i<m$ pull back to $A^{(r)}(t_i+b'_{i,\ell}(v))$ and the unbounded coordinate $s_m$ pulls back to $\E(t_m) \in \cB'_\infty$, so we only need to deal with the functions $A^{(r)}(s_m+b_{m,\ell}(w))$ for $\ell \leq k_m$.
These pull back to the functions $A^{(r)}(\E(t_m)+b_{m,\ell}(v_1,\ldots,v_p))$, so we need to show that these agree with functions in $\cB_\infty'$ on $Z$.
As $Z=G\inv(0)$, we have
\[
\E(t_m)+b_{m,\ell}(v_1,\ldots,v_p)= \E(t_m+v_{p+\ell})
\]
on $Z$, where $t_m+v_{p+\ell}>R'-1/2>0$.
The Abel equation gives
\[
A\bigl(\E(t_m)+b_{m,\ell}(v_1,\ldots,v_p)\bigr)= A(t_m+v_{p+\ell})+1 \in \cB_0',
\]
and for $r>0$, Lemma~\ref{lem:shift-derivatives} gives
\[
A^{(r)}\bigl(\E(t_m)+b_{m,\ell}(v_1,\ldots,v_p)\bigr)
=e^{-r(t_m+v_{p+\ell})}\sum_{j=1}^r s(r,j)A^{(j)}(t_m+v_{p+\ell})\in \cB_\infty'.
\]
Now Lemma~\ref{lem:change-variables} gives the desired $\cC'$-system $F'$.
\end{proof}

\begin{lemma}[Merging]\label{lem:merge}
Suppose that $m\geq2$, fix $M \in \R^{>0}$, and put $R'\coloneqq R+M$.
Let $\cC'$ be the $(m-1,p+1,n)$-configuration with box $U'\coloneqq U\times(-M,M)$, bound $R'$, margin $\epsilon$, offsets $b'_{i,\ell}(v)\coloneqq b_{i,\ell}(v_1,\ldots,v_p)$ for $i<m-1$ and $\ell\leq k_i$, and the $k'_{m-1}\coloneqq k_{m-1}+k_m$ offsets
\[
b'_{m-1,\ell}(v)\coloneqq \begin{cases}
b_{m-1,\ell}(v_1,\ldots,v_p) &\text{for } \ell\leq k_{m-1},\\
v_{p+1}+b_{m,\ell-k_{m-1}}(v_1,\ldots,v_p)&\text{for }k_{m-1}<\ell\leq k_{m-1}+k_m.
\end{cases}
\]
Define $\pi\colon\Omega'\to\Omega$ by
\[
\pi(t,v,z)\coloneqq(t_1,\ldots,t_{m-1},t_{m-1}+v_{p+1},v_1,\ldots,v_p,z).
\]
Then there is a $\cC'$-system $F'$ such that $\pi$ restricts to a bijection
\[
Z_{\reg}(F')\to\{(s,w,y)\in Z_{\reg}(F):\ |s_m-s_{m-1}|<M,\ s_i>R'\text{ for }i<m\}.
\]
\end{lemma}
\begin{proof}
The margin condition~\eqref{eq:margin} holds for $\cC'$, as $R'\geq R$ and $R'+v_{p+1}\geq R$ on $\overline{U'}$, so $\cC'$ is a configuration.
The map $\pi$ takes values in $\Omega$, since $t_{m-1}+v_{p+1}>R'-M=R$.
We apply Lemma~\ref{lem:change-variables} with $k=0$, so $Z_{\reg}(G)=\Omega'$ and
\[
O=\pi(\Omega') = \{(s,w,y)\in\Omega:\ |s_m-s_{m-1}|<M,\ s_i>R'\text{ for }i<m\}.
\]
The conclusion of Lemma~\ref{lem:change-variables} gives the desired $\cC'$-system $F'$, so we need only check that the conditions hold.
\eqref{change-variables1} is vacuous as $k=0$, and~\eqref{change-variables2} is immediate, as $\pi$ is an affine bijection from $\Omega'$ onto the open set $O$, so it remains to check~\eqref{change-variables3}.
A function $h(w) \in \cA(U)$ pulls back along $\pi$ to $v\mapsto h(v_1,\ldots,v_p)$, and the coordinates of $y$, the unbounded coordinates $s_i$ for $i<m$, and the functions $A^{(r)}(s_i+b_{i,\ell}(w))$ for $i<m$ pull back to the corresponding elements of $\cB'_0$.
The unbounded coordinate $s_m$ pulls back to $t_{m-1}+v_{p+1}$, and for each $\ell \leq k_m$ and each $r$, the function $A^{(r)}(s_m+b_{m,\ell}(w))$ pulls back to
\[
A^{(r)}\bigl(t_{m-1}+v_{p+1}+b_{m,\ell}(v_1,\ldots,v_p)\bigr)=A^{(r)}\bigl(t_{m-1}+b'_{m-1,k_{m-1}+\ell}(v)\bigr)\in \cB_0'.\qedhere
\]
\end{proof}

\begin{lemma}[Bounding]\label{lem:bound}
Let $M \in \R$ with $M>R$.
Let $\cC'$ be the $(m-1,p+1,n)$-configuration with box $U'\coloneqq U\times(R,M)$, bound $R$, margin $\epsilon$, and offsets $b'_{i,\ell}(v)\coloneqq b_{i,\ell}(v_1,\ldots,v_p)$ for $i<m$ and $\ell\leq k_i$.
Define $\pi\colon\Omega'\to\Omega$ by
\[
\pi(t,v,z)\coloneqq(t_1,\ldots,t_{m-1},v_{p+1},v_1,\ldots,v_p,z).
\]
Then there is a $\cC'$-system $F'$ such that $\pi$ restricts to a bijection
\[
Z_{\reg}(F')\to\{(s,w,y)\in Z_{\reg}(F):\ s_m<M\}.
\]
\end{lemma}
\begin{proof}
The margin condition~\eqref{eq:margin} holds for $\cC'$ as it holds for $\cC$, so $\cC'$ is a configuration.
The map $\pi$ takes values in $\Omega$, since $v_{p+1}>R$.
We apply Lemma~\ref{lem:change-variables} with $k=0$, so $Z_{\reg}(G)=\Omega'$ and
\[
O=\pi(\Omega')=\{(s,w,y)\in\Omega:\ s_m<M\}.
\]
Again, the conclusion of Lemma~\ref{lem:change-variables} gives the desired $\cC'$-system $F'$, so we need only check that the conditions hold.
\eqref{change-variables1} is vacuous as $k=0$, and~\eqref{change-variables2} is immediate, as $\pi$ is a permutation of coordinates, so it remains to check~\eqref{change-variables3}.
As in the last two proofs, the functions $h(w) \in \cA(U)$, the coordinates of $y$, the unbounded coordinates $s_i$ for $i<m$, and the functions $A^{(r)}(s_i+b_{i,\ell}(w))$ for $i<m$ pull back along $\pi$ to the corresponding elements of $\cB'_0$.
The unbounded coordinate $s_m$ pulls back to the coordinate function $v_{p+1}\in\cA(U')$, and for each $\ell \leq k_m$ and each $r$, the function $A^{(r)}(s_m+b_{m,\ell}(w))$ pulls back to
\[
A^{(r)}\bigl(v_{p+1}+b_{m,\ell}(v_1,\ldots,v_p)\bigr).
\]
This function belongs to $\cA(U')$:\ take an open set $V\supseteq\overline U$ to which $b_{m,\ell}$ has a real-analytic extension $\widetilde b_{m,\ell}$, and note that the set of $v\in V\times\R$ with $v_{p+1}+\widetilde b_{m,\ell}(v_1,\ldots,v_p)>0$ is open and contains $\overline{U'}$ by~\eqref{eq:margin}.
Then $A^{(r)}\bigl(v_{p+1}+\widetilde b_{m,\ell}(v_1,\ldots,v_p)\bigr)$ is real analytic on this set.
\end{proof}

We are now ready to prove Theorem~\ref{thm:regular}.
Note that if a smooth map $\pi$ restricts to a bijection between two sets of regular zeros, then by transfer its interpretation restricts to a bijection between the corresponding sets of regular zeros in $\sR$.
As $\pi$ maps standard points to standard points, the preimage of a nonstandard point is nonstandard.

\begin{proof}[Proof of Theorem~\ref{thm:regular}]
By Propositions~\ref{prop:base-case} and~\ref{prop:exp}, it suffices to prove $\PP(m,0)$ for $m\geq1$, assuming $\PP(m',q)$ for all $m'<m$ and all $q$.
Suppose towards a contradiction that a base system $F$ with $m$ unbounded coordinates has infinitely many regular zeros.
By Fact~\ref{fact:transfer-basics}, $F$ has a nonstandard regular zero $(s,w,y)\in\sR^\nu$.
We show that $s$ is logarithmically separated, contradicting Proposition~\ref{prop:separated}.

We have $s_i>0$ for all $i$, and we claim that $s$ is positive infinite.
Suppose not, so after permuting unbounded coordinates (and their respective offsets), we can arrange that $s_m$ is bounded.
Choose a real $M>s_m$ (so $M>R$).
Then Lemma~\ref{lem:bound} gives an $(m-1,p+1,n)$-configuration $\cC'$ and a $\cC'$-system $F'$ with a nonstandard regular zero.
By Fact~\ref{fact:transfer-basics}, $F'$ has infinitely many regular zeros as well.
By Remark~\ref{rem:systems-exp-closure}, this contradicts our assumption that $\PP(m-1,q)$ holds for all $q$.

Now we show that $s$ is logarithmically separated.
Suppose that $\log^{\circ k}(s_i)-\log^{\circ k'}(s_j)$ is bounded for some $i\ne j$ and $k,k'\in\N$.
Then $L^{\circ k}(s_i)-L^{\circ k'}(s_j)$ is bounded as well by Fact~\ref{fact:L-log}, so we may choose a real $M>0$ with $|L^{\circ k}(s_i)-L^{\circ k'}(s_j)|< M$.
After permuting the unbounded coordinates, we may assume that $i=m$ and $j=m-1$.
As $s$ is positive infinite, $(s,w,y)$ lies in the set described in Lemma~\ref{lem:lift}, and its preimage has positive infinite unbounded coordinates $s_1,\ldots,s_{m-1},L(s_m)$.
Thus, we may apply Lemma~\ref{lem:lift} $k$ times to the $m$th unbounded coordinate and (by swapping coordinates) $k'$ times to the $(m-1)$st unbounded coordinate.
This gives an $(m,p',n)$-configuration $\cC'$ with bound $R'$ and a $\cC'$-system $F'$ with a nonstandard regular zero $(t,v,z)$ with
\[
t_m=L^{\circ k}(s_m),\qquad t_{m-1}=L^{\circ k'}(s_{m-1}),\qquad t_i=s_i\text{ for }i<m-1.
\]
Then $|t_m-t_{m-1}|< M$, and $t_i>R'+M$ for $i<m$, as $t_i$ is positive infinite.
Thus $(t,v,z)$ lies in the set described in Lemma~\ref{lem:merge} (applied to $\cC'$ and $F'$), and its preimage is a nonstandard regular zero of a $\cC''$-system $F''$ for an $(m-1,p'+1,n)$-configuration $\cC''$.
Again, $F''$ must have infinitely many regular zeros, so this contradicts our assumption that $\PP(m-1,q)$ holds for all $q$, by Remark~\ref{rem:systems-exp-closure}.
\end{proof}

\section{O-minimality}\label{sec:omin}

In~\cite{Lion}, Lion proves uniform bounds on the number of connected components of fibers of functions in certain \emph{geometric families}.
Using the complement theorems of Wilkie and Karpinski--Macintyre~\cite{Wilkie,KarpinskiMacintyre}, he deduces o-minimality for the expansion of the reals by these families; see also~\cite{Ambrozy} for more details.

In this section, we consider a family consisting of $A$, its derivatives, and restricted analytic functions.
Using Theorem~\ref{thm:regular}, we show in Proposition~\ref{prop:zeroregular} that this family is $0$-regular in the sense below.
Using Lion's bound and Wilkie's theorem of the complement~\cite{Wilkie}, we see that it generates an o-minimal structure on $\R$.

\subsection{Geometric families and o-minimality}\label{subsec:geometric}

A family $\cF=(\cF_n)_{n\geq1}$ of sets of functions
$\R^n\to\R$ is \textbf{geometric} if, for all $n,d\geq1$:
\begin{enumerate}[label=(G\arabic*), align=right]
\item\label{geometric1} $\cF_n$ is an $\R[x_1,\ldots,x_n]$-algebra.
\item\label{geometric2} If $F\in\cF_n$ vanishes nowhere on $\R^n$, then $1/F\in\cF_n$.
\item\label{geometric3} If $F\in\cF_n$ and $\lambda\colon\R^d\to\R^n$ is an affine map, then $F\circ \lambda \in \cF_d$.
\end{enumerate}

Let $\cF=(\cF_n)_{n\geq1}$ be a geometric family of smooth functions.
It is \textbf{closed under partial differentiation} if $\partial_{x_j}\cF_n\subseteq\cF_n$ for all $n\geq1$ and $j\in \{1,\ldots,n\}$.
It is \textbf{$0$-regular} if for all $n \geq 1$ and all $F \in \cF_n^n$ and all $a \in \R^n$, the set $Z_{\reg}(F-a) = \{x \in F\inv(a):\det DF(x) \neq 0\}$ is finite.

Closure under partial differentiation implies Lion's property of a geometric family being \emph{regular} (Lion's regularity is a relaxation of this condition, allowing one to ignore finitely many affine hyperplanes), and $0$-regularity is Lion's property of having \emph{finite regular $0$-fibers}.
For $X\subseteq\R^n$, let $\operatorname{cc}(X)\in\N\cup\{\infty\}$ be the number of connected components of $X$.
Lion's theorem allows us to deduce \emph{uniformly finite fibers}:

\begin{fact}[{\cite[Th\'eor\`eme~2]{Lion}}]\label{fact:Lion}
Let $\cF$ be a geometric family of smooth functions that is closed under partial differentiation and $0$-regular.
Then for all $d,n\geq1$ and $H\in\cF_d^n$, there is $N$ with $\operatorname{cc}(H\inv(a))\leq N$ for every $a\in\R^n$.
\end{fact}

We will also need the following criterion of Wilkie:

\begin{fact}[{\cite[Theorem~1.9]{Wilkie}}]\label{fact:Wilkie}
Let $\cR$ be an expansion of the real field by smooth functions.
Suppose that for every $n\geq1$ and every quantifier-free $\cR$-definable $X\subseteq\R^n$, there is $N$ such that $\operatorname{cc}(X\cap V)\leq N$ for every affine subspace $V\subseteq\R^n$.
Then $\cR$ is o-minimal.
\end{fact}

The following theorem is a special case of Lion's o-minimality theorem, which he deduces from uniformly finite fibers (Fact~\ref{fact:Lion} above).
While Lion uses Karpinski and Macintyre's generalization of Wilkie's theorem, we can give a quicker argument using Fact~\ref{fact:Wilkie} directly since our functions are smooth.

\begin{theorem}[An o-minimality criterion for smooth families]
\label{thm:smooth-family}
Let $\cF=(\cF_n)_{n\geq1}$ be a geometric family of smooth functions that is closed under partial differentiation and $0$-regular.
Then the expansion $\cR$ of the real field by all functions in $\cF$ is o-minimal.
\end{theorem}
\begin{proof}
For $n\geq1$, let $\cS_n$ be the collection of sets of the form
\[
\{x \in \R^n:\exists u (G(x,u) = 0)\}
\]
where $G \in \cF_{n+r}$ for some $r$.
Geometrically, these sets are just projections of the sets $G\inv(0)$, so in particular, the projection of a set $X \in \cS_n$ onto $\R^m$ belongs to $\cS_m$ for $m\leq n$.
The axiom~\ref{geometric3} allows us to view $G(x,u) \in \cF_{n+r}$ and $H(x,v) \in \cF_{n+s}$ as functions in $\cF_{n+r+s}$, so $GH$ and $G^2+H^2 \in \cF_{n+r+s}$ as well by~\ref{geometric1}.
It follows that each $\cS_n$ is closed under unions and intersections.

We claim that every quantifier-free $\cR$-definable set $X \subseteq \R^n$ belongs to $\cS_n$.
We first show that for every $\cR$-term $t(x_1,\ldots,x_n)$ with parameters, its graph $\operatorname{Gr}(t)$ belongs to $\cS_{n+1}$.
When $t \in \R[x_1,\ldots,x_n]$, this holds by~\ref{geometric1}, so we may assume that $t = F(t_1,\ldots,t_k)$ for terms $t_1,\ldots,t_k$ with graphs in $\cS_{n+1}$ and $F \in \cF_k$.
Take for each $i \leq k$ a function $H_i \in \cF_{n+1+r_i}$ such that $t_i(x) = y \iff \exists u_i(H_i(x,y,u_i) = 0)$.
Then
\[
t(x) = y \iff \exists z_1,\ldots,z_k,u_1,\ldots,u_k\Bigl(\sum_{i=1}^k H_i(x,z_i,u_i)^2 + \bigl(F(z_1,\ldots,z_k)-y\bigr)^2 =0\Bigr),
\]
where the right-hand side is in $\cS_{n+1}$ by~\ref{geometric1} and~\ref{geometric3}.
For any term $t$, we have
\begin{align*}
t(x) = 0 &\iff \exists y((x,y) \in \operatorname{Gr}(t)\text{ and }y=0),\\
t(x)>0 &\iff \exists y,z((x,y) \in \operatorname{Gr}(t) \text{ and }yz^2-1=0).
\end{align*}
As each $\cS_n$ is closed under unions and intersections, and projections of sets in $\cS_{n+1}$ belong to $\cS_n$, the set of $x$ for which $t(x) = 0$ belongs to $\cS_n$, as do the sets on which $t>0$, $t\leq 0$, and $t\neq 0$.
This completes the proof of the claim.

Fix $X \in \cS_n$.
We will find $N$ such that $\operatorname{cc}(X\cap V) \leq N$ for every affine subspace $V \subseteq\R^n$; the theorem follows by Fact~\ref{fact:Wilkie}.
Take $r$ and $G \in \cF_{n+r}$ with
\[
X = \pi(G\inv(0)) = \{x:\exists u(G(x,u) = 0)\},
\]
where $\pi\colon\R^{n+r}\to\R^n$ is the projection.
Let $v = (v_{i,j})_{1\leq i,j\leq n}$ be a tuple of $n^2$ variables, and let $\widetilde G\colon\R^{n+r+n^2} \to \R^{1+n+n^2}$ be the map
\[
(x,u,v) \mapsto \bigl(G(x,u),(v_{i,1}x_1+\cdots+v_{i,n}x_n)_{i\leq n},v\bigr).
\]
Then $\widetilde G\in\cF_{n+r+n^2}^{1+n+n^2}$ by~\ref{geometric1} and~\ref{geometric3}, so Fact~\ref{fact:Lion} gives $N$ with $\operatorname{cc}(\widetilde G\inv(a))\leq N$ for every $a \in \R^{1+n+n^2}$.
Now given an affine subspace $V \subseteq \R^n$, take a matrix $M = (M_{i,j})_{1\leq i,j\leq n}$ and a tuple $b \in \R^n$ with $V = \{x \in \R^n :Mx = b\}$.
Then
\[
x \in X \cap V \iff \exists u(G(x,u) = 0)\text{ and }Mx = b\iff \exists u,v\bigl((x,u,v) \in \widetilde G\inv(0,b,M)\bigr).
\]
The set $\widetilde G\inv(0,b,M)$ has at most $N$ connected components, so its projection $X \cap V$ has at most $N$ connected components as well.
\end{proof}

\subsection{O-minimality of \texorpdfstring{$\R_{\an,A}$}{R\_an,A}}\label{subsec:main-proof}

For $x \in \R$ and each $r$, put
\[
\varphi(x) \coloneqq \frac{x}{\sqrt{1+x^2}},\qquad \psi(x) \coloneqq \frac{1}{\sqrt{1+x^2}},\qquad A_r(x)\coloneqq A^{(r)}(1+x^2).
\]
Then $\varphi$, $\psi$, and each $A_r$ are real analytic on $\R$.
The map $\varphi$ is an increasing bijection $\R\to (-1,1)$.

For $n\geq1$, let $\cH_n$ denote the algebra of functions $\R^n\to\R$ generated by the coordinate functions $x_1,\ldots,x_n$ and the functions
\[
A_r\circ\lambda,\qquad \psi\circ\lambda,\qquad f(\varphi\circ\lambda_1,\ldots,\varphi\circ\lambda_d),
\]
where $r$ varies, $d\geq1$, $\lambda,\lambda_1,\ldots,\lambda_d\colon\R^n\to\R$ are affine, and $f$ is real analytic on an open neighborhood of $[-1,1]^d$.
Put
\[
\cG_n=\{P/Q:P,Q\in\cH_n\text{ and } Q(x)\ne0\text{ for all }x\in\R^n\},
\]
and write $\cG=(\cG_n)_{n\geq1}$.

The family $\cG$ is geometric by construction, and $\cG_n\subseteq C^\omega(\R^n)$ for each $n$.
We have
\[
\varphi'(x) = \psi^3(x),\qquad \psi'(x) = -x\psi^3(x),\qquad A_r'(x) = 2x A_{r+1}(x).
\]
As partial derivatives of affine functions are constant and each partial derivative of $f$ is again analytic on a neighborhood of $[-1,1]^d$, the chain rule gives $\partial_{x_j}\cH_n\subseteq\cH_n$, and the quotient rule then shows that $\cG$ is closed under partial differentiation.

\begin{proposition}\label{prop:zeroregular}
For every $n\geq1$, $F= (F_1,\ldots,F_n)\in\cG_n^n$, and $a \in \R^n$, the set $Z_{\reg}(F-a)$ is finite.
\end{proposition}
\begin{proof}
For each $i$, take $P_i,Q_i\in \cH_n$ with $F_i = P_i/Q_i$.
Put
\[
H_i \coloneqq Q_i(F_i-a_i) = P_i-a_iQ_i \in \cH_n,
\]
so $H\coloneqq(H_1,\ldots,H_n)$ satisfies $H \inv(0) = F\inv(a)$ and for $x \in F\inv(a)$, we have $DH(x) = \operatorname{diag}(Q_1(x),\ldots,Q_n(x))DF(x)$.
Thus $Z_{\reg}(F-a)=Z_{\reg}(H)$.
By replacing $F$ with $H$, we may assume that $F \in \cH_n^n$ and that $a = 0$, so we need to show that $Z_{\reg}(F)$ is finite.

Fix an expression of each $F_i$ as a polynomial in $x$ and generators of $\cH_n$.
Let $\lambda_1,\ldots,\lambda_m$ enumerate the affine maps for which a generator $A_r \circ \lambda$ occurs in one of these expressions, and let $\mu_1,\ldots,\mu_k$ enumerate the affine maps for which a generator $\psi\circ \mu$ or $f(\varphi\circ\mu_{j_1},\ldots,\varphi\circ\mu_{j_d})$ appears in one of these expressions.
We fix the following $(m,2k,n)$-configuration $\cC$:\ take unbounded coordinates $s = (s_1,\ldots,s_m)$, bounded coordinates $(u,v) = (u_1,\ldots,u_k,v_1,\ldots,v_k)$, and auxiliary coordinates $x = (x_1,\ldots, x_n)$.
Each unbounded coordinate $s_i$ only gets a single offset $0$ (so $k_i=1$ and $b_{i,1}=0$).
Take $U \coloneqq (0,2)^k\times(-1,1)^k$ and $R = \epsilon = 1/2$, so the margin~\eqref{eq:margin} holds, and
\[
\Omega = (1/2,\infty)^m \times (0,2)^k\times(-1,1)^k\times \R^n.
\]
We define maps $\Lambda\colon\R^n\to\R^m$ and $\Psi,\Phi\colon\R^n\to\R^k$ by
\[
\Lambda \coloneqq (1+\lambda_1^2,\ldots,1+\lambda_m^2),\qquad \Psi \coloneqq (\psi\circ \mu_1,\dots, \psi\circ \mu_k),\qquad \Phi \coloneqq (\varphi\circ \mu_1,\dots, \varphi\circ \mu_k).
\]
We set $\Theta\coloneqq (\Lambda,\Psi,\Phi) \colon \R^n\to \R^{m+2k}$, so $(\Theta(x),x) \in \Omega$ for $x \in \R^n$.
For each $F_i$, we may take a function $\widetilde F_i \in \cB_0$ with $F_i(x) = \widetilde F_i(\Theta(x),x)$.
Let $\widetilde F = (\widetilde F_1,\ldots,\widetilde F_n)$ and set
\[
G(s,u,v,x)\coloneqq\bigl(s-\Lambda(x),\ \bigl(u_i^2(1+\mu_i(x)^2)-1\bigr)_{i\leq k},\ \bigl(v_i-\mu_i(x)u_i\bigr)_{i\leq k}\bigr).
\]
Then $G \in \cB_0^{m+2k}$ and $G\inv(0) = \{(\Theta(x),x):x \in \R^n\}$.

Let $\pi\colon \Omega\to \R^n$ be the projection map onto the last $n$ coordinates, so $\pi(s,u,v,x) = x$.
We will show that $\pi$, $\widetilde F$, and $G$ satisfy the conditions in Lemma~\ref{lem:regularity-operations}.
We have
\[
D_{(s,u,v)}G=\begin{pmatrix}
I_m & 0 & 0\\
0 & \operatorname{diag}\bigl(2u_i(1+\mu_i(x)^2)\bigr) & 0\\
0 & -\operatorname{diag}\bigl(\mu_i(x)\bigr) & I_k
\end{pmatrix},
\]
so $DG$ has rank $m+2k$ on $\Omega$, as $u_i>0$ there; in particular, every zero of $G$ is regular and $Z_{\reg}(G)=G\inv(0)=\{(\Theta(x),x):x\in\R^n\}$.
As $\pi|_{Z_{\reg}(G)}$ is the inverse of the smooth map $x\mapsto(\Theta(x),x)$, it is a diffeomorphism $Z_{\reg}(G)\to \R^n$.
For $(\Theta(x),x) \in Z_{\reg}(G)$, we have
\[
\widetilde{F}(\Theta(x),x) = F(x) = (F \circ \pi)(\Theta(x),x).
\]
Applying Lemma~\ref{lem:regularity-operations}, we see that $\pi$ restricts to a bijection $Z_{\reg}((\widetilde F,G))\to Z_{\reg}(F)$.
As $(\widetilde F,G)$ is a base $\cC$-system, $Z_{\reg}((\widetilde F,G))$ is finite by Theorem~\ref{thm:regular}, so $Z_{\reg}(F)$ is finite as well.
\end{proof}

By Proposition~\ref{prop:zeroregular} and Theorem~\ref{thm:smooth-family}, we have:

\begin{corollary}\label{cor:G-omin}
The expansion of the real field by all functions in $\cG$ is o-minimal.
\end{corollary}

Now we prove our main theorem.

\begin{proof}[Proof of Theorem~\ref{thm:main}]
Let $\cR$ be the expansion of the real field by all functions in $\cG$.
We claim that $\cR$ and $\R_{\an,A}$ define the same sets.
Clearly, each function in $\cG$ is definable in $\R_{\an,A}$, as $A_r$ is definable from $A|_{[1,\infty)}$ and $\varphi,\psi$ are semialgebraic.
Conversely, $A(u) = A_0(\sqrt{u-1})$ for $u \geq 1$, and for $f \colon [-1,1]^d\to \R$ restricted analytic, we can first recover the restriction $f|_{(-1,1)^d}$ by composing $x\mapsto f(\varphi(x_1),\ldots,\varphi(x_d))$ with the inverse of $\varphi$ coordinatewise, and then we recover the graph of $f$ as the closure of the graph of $f|_{(-1,1)^d}$.
Theorem~\ref{thm:main} follows from Corollary~\ref{cor:G-omin}.
\end{proof}

\section{Optimality}\label{sec:optimality}
Throughout this section, $b$ and $c$ denote arbitrary real numbers; we drop the standing assumption $c\leq1$.
We let $\E_b\colon \C\to \C$ be the function $z\mapsto e^z-b$, and likewise for $\E_c$.
In this section, a real-analytic Abel function for $\E_b$ is a real-analytic function $A$ on a half-line $(t,\infty)$ with $A'>0$ and $A(\E_b(x))=A(x)+1$ for all $x>t$; unlike the rest of the paper, we now allow the domain of $A$ to be any half-line that $\E_b$ maps into itself.

In this section, we show that Theorem~\ref{thm:main} is in some sense optimal:\ if two real-analytic Abel functions for $\E_b$ and $\E_c$ respectively are both definable in an o-minimal expansion of the real field, then $b = c$ and the two functions differ by a constant.
This is even true if one only assumes that the germs at $+\infty$ of the two functions belong to a common Hardy field.
Before proving this, we recall the following theorem.

\begin{fact}[{Phragm\'en--Lindel\"of~\cite[Theorem~VI.4.1]{Conway}}]\label{fact:pl}
Let $U\subseteq\C$ be a simply connected region and let $f,\varphi \colon U\to \C$ be holomorphic functions with $\varphi$ bounded and nonvanishing.
Let $M \in \R$ and suppose that for $w$ in the extended boundary of $U$ (i.e.\ the boundary of $U$ in $\C_{\infty}$), either $\limsup_{z\to w}|f(z)|\leq M$ or $\limsup_{z\to w}|f(z)|\,|\varphi(z)|^\epsilon\leq M$ for all $\epsilon>0$.
Then $|f|\leq M$ on $U$.
\end{fact}

\begin{proposition}\label{prop:nonconj}
Let $a \in\R$, and let $h$ be a real-analytic function on a neighborhood of $[a,\infty)$ such that $h(\E_c(x))=\E_b(h(x))$ for $x\geq a$.
If $|h(x)-x|$ is bounded on $[a,\infty)$, then $b=c$.
\end{proposition}
\begin{proof}
For $z\in\C\setminus(-\infty,-c]$ put $L_c(z)\coloneqq\Log(z+c)$, where $\Log$ is the principal branch of the logarithm, and put $\delta(x)\coloneqq h(x)-x$.
Substituting $h(t)=t+\delta(t)$ in the hypothesis gives $e^x-c+\delta(\E_c(x))=e^{x+\delta(x)}-b$, hence
\[
e^x\bigl(e^{\delta(x)}-1\bigr)=\delta(\E_c(x))+b-c.
\]
As $x\to+\infty$, the right side is bounded, so $\delta(x)\to 0$.
Thus
\begin{equation}\label{eq:limit}
e^x\delta(x) = e^x(e^{\delta(x)}-1)\frac{\delta(x)}{e^{\delta(x)}-1}\to b-c\qquad(x\to+\infty),
\end{equation}
where we replace $\frac{\delta(x)}{e^{\delta(x)}-1}$ with $1$ when $\delta(x) = 0$.
Fix $C>|b-c|$.
By increasing $a$, we arrange that $a\geq1$ and that for $x\in [a,\infty)$ we have
\begin{equation}\label{eq:a-choice}
\E_c(x)> e^{x/2}>\exp\bigl(\sqrt{x+|c|+4}\bigr)+|b|> x+2>1/2>Ce^{-x}> |\delta(x)|.
\end{equation}

Let $I\coloneqq[a,\E_c(a)+1]$.
Since $h$ is real-analytic, it is holomorphic on a disk centered at each point of $I$.
Any two of these disks that meet do so in a convex set containing a real interval, so these extensions yield a holomorphic function on an open neighborhood of $I$.
As $|\delta(x)|<1/2$ on $I$ by~\eqref{eq:a-choice}, we can take $s\in(0,1)$ such that this neighborhood contains the closed box $\{z:\Re z\in I, |\Im z|\leq s\}$ and such that $|h(z)-z|\leq1$ on this box.
For $n\in\N$ put
\[
D_n\coloneqq\bigl\{z:\E_c^{\circ n}(a)<\Re z<\E_c^{\circ(n+1)}(a)+1, |\Im z|<s\bigr\}.
\]
Then $D_n \cap D_{n+1}$ is nonempty for each $n$ and $D \coloneqq \bigcup_nD_n=\{z:\Re z>a, |\Im z|<s\}$.
We show by induction on $n$ that $h$ extends to a holomorphic function on $D_0\cup\dots\cup D_n$ with
\begin{equation}\label{eq:bound}
|h(z)|< \exp( \Re z/2).
\end{equation}
For $n=0$, $D_0$ is the interior of the closed box above, so $|h(z)-z|\leq1$ on $D_0$.
Using~\eqref{eq:a-choice} and the bound $s<1$, we get $|h(z)|\leq |z|+1<\Re z+2<\exp(\Re z/2)$ on $D_0$.
Let $n\geq1$ and let $z\in D_n$.
Since $\E_c^{\circ n}(a)<\Re z<\exp(\E_c^{\circ n}(a))-c+1$ and $|\Im z|<1$, we have 
\[
\exp(\E_c^{\circ(n-1)}(a))<\Re z+c\leq|z+c|<\Re z+c+1<\exp(\E_c^{\circ n}(a))+2.
\]
As $\Re L_c(z)=\log|z+c|$ and $\log(e^y+2)<y+1$ for $y\geq1$, this gives
\[
\E_c^{\circ (n-1)}(a)<\Re L_c(z)<\log(\exp(\E_c^{\circ n}(a))+ 2)<\E_c^{\circ n}(a)+1.
\]
Likewise, $|\Im L_c(z)| =|\arg(z+c)|<s$, as $\Re(z+c)>e^a>1$ and $|\Im z|<s$, so $L_c(z) \in D_{n-1}$.
Thus $\E_b\circ h \circ L_c$ is holomorphic on $D_n$ and agrees with $h$ on $D_n \cap \R$, so we need only check that $\E_b\circ h \circ L_c$ satisfies the bound~\eqref{eq:bound}.
For $z \in D_n$, our inductive hypothesis gives $|h(L_c(z))|<\exp(\Re L_c(z)/2) = \sqrt{|z+c|} <\sqrt{\Re z+|c|+1}$, so putting $h(z)\coloneqq\E_b(h(L_c(z)))$, we have
\[
|h(z)| \leq \exp|h(L_c(z))|+|b|< \exp\sqrt{\Re z+|c|+1}+|b|<\exp(\Re z/2),
\]
where the final inequality follows from~\eqref{eq:a-choice}.
This completes the claim, and we view $h$ as a holomorphic function on $D$ satisfying~\eqref{eq:bound}.

Now put $R\coloneqq\E_c(a)+\pi/s$ and $S\coloneqq\{z\in \C:\Re z>R, |\Im z|<\pi\}$.
For $z \in S$, we have
\[
\Re L_c(z) \geq\log(\Re z+c) >a,\qquad |\Im L_c(z)| = |\arg(z+c)|<\pi/(R+c)<s,
\]
where the latter inequality uses that $R = \pi/s+\E_c(a)>\pi/s-c$.
Thus, $L_c(z) \in D$, and as before, the map $\E_b\circ h\circ L_c$ is a holomorphic extension of $h$ to $S$.
For $z \in S$, we have $|z+c|\leq \Re z+ |c|+4$, so the same computation as above gives~\eqref{eq:bound} on $S$ as well.
Note that $h(\bar z) = \overline{h(z)}$ on $S$ by symmetry of $S$ and the Schwarz reflection principle.

For $z =x+\imag y \in S$, we set $f(z) \coloneqq (e^{h(z)}- e^z+c-b)\exp((1-\imag/2)e^z)$, so
\[
|f(z)| = |e^{h(z)}- e^z+c-b|\exp(e^x(\cos y+\tfrac{1}{2}\sin y)).
\]
We will apply the Phragm\'en--Lindel\"of theorem to $f$ on the region
\[
U \coloneqq \{x+\imag y:x>R+1\text{ and }0<y<3\pi/4\},
\]
so $\overline U\subseteq S$.
Along the bottom edge of $\overline U$ (that is, along $y = 0$), \eqref{eq:a-choice} gives
\[
|f(z)| = |e^{h(x)}- e^x+c-b|e^{e^x}= |\E_b(h(x))- \E_c(x)|e^{e^x} =|\delta(\E_c(x))|e^{\E_c(x)}e^c<Ce^c.
\]
On the top edge of $\overline U$, \eqref{eq:bound} gives $|e^{h(z)}| \leq e^{e^{x/2}}$, so
\[
|f(z)| = |e^{h(z)}-e^z+c-b|e^{-e^x/(2\sqrt{2})}\leq (e^{e^{x/2}} +e^x+|c-b|)e^{-e^x/(2\sqrt{2})}\to 0\quad(x\to \infty).
\]
The left edge of $\overline U$ is compact, so we find a bound $M$ with $|f(z)|\leq M$ on the boundary of $U$.
Now we see what happens as $x\to \infty$ inside $U$.
Fix $\theta \in (1,4/3)$, set $\varphi(z)\coloneqq\exp(-e^{\theta(z-3\pi \imag/8)})$, and set $\alpha\coloneqq\cos(3\pi\theta/8)>0$.
Then for $y \in [0,3\pi/4]$, we have $|\theta(y-3\pi/8)|\leq3\pi\theta/8$, so $\cos(\theta(y-3\pi/8))\geq\alpha$ and
\[
|\varphi(z)| = |\exp(-e^{\theta x}e^{\imag\theta(y-3\pi/8)})| = \exp(-e^{\theta x}\cos(\theta(y-3\pi/8)))\leq e^{-\alpha e^{\theta x}}\leq1.
\]
In particular, $\varphi$ is bounded and nonvanishing on $U$.
Using that $\cos y+\tfrac12\sin y<2$ and~\eqref{eq:bound}, we have
\[
|f(z)|\leq (e^{e^{x/2}}+e^x+|c-b|)e^{2e^x}\leq e^{3e^x} \quad\text{for large }x.
\]
Combining these, we see that for each $\epsilon >0$, we have
\[
|f(z)|\,|\varphi(z)|^\epsilon\leq e^{3e^x-\epsilon\alpha e^{\theta x}}\to 0\quad (x\to \infty).
\]
Thus Fact~\ref{fact:pl} applies and we get $|f|\leq M$ on $U$.

Now put $g(z)\coloneqq (\E_b(h(z))-\E_c(z))\exp(e^z)$, so $g(z) = f(z)\exp(\frac{\imag}{2}e^z)$ and if $z \in \overline U$, then
\[
|g(z)| = |f(z)|\exp(-\tfrac{1}{2}e^x\sin y)\leq M\exp(-\tfrac{1}{2}e^x\sin y)\leq M.
\]
As $g(\bar z) = \overline{g(z)}$, we also have $|g(z)|\leq M$ whenever $\Re z\geq R+1$ and $|\Im z|\leq 3\pi/4$.
Let $t \in (0,1)$ and let $x>R+2$.
For each $y \in [0,t]$, the function $g$ is bounded by $M$ on the disk of radius $1/2$ centered at $x+\imag y$, so Cauchy's estimate gives $|g'(x+\imag y)|\leq 2M$.
Integrating $g'$ along the line segment from $x$ to $x+\imag t$, we get
\[
|g(x)|\leq |g(x+\imag t)| + 2Mt \leq M\exp(-\tfrac{1}{2}e^x\sin t)+2Mt,
\]
so $\limsup_{x\to\infty}|g(x)|\leq 2Mt$.
This holds for all $t$, so $g(x)\to 0$.
Now we compute
\[
g(x) = (\E_b(h(x))- \E_c(x))\exp(e^x) = \delta(\E_c(x))e^{\E_c(x)}e^c\to0.
\]
Composing with $L_c$, we get $\delta(x)e^x\to 0$ as $x\to \infty$ as well.
In light of~\eqref{eq:limit}, this gives $b = c$.
\end{proof}

\begin{theorem}\label{thm:nolimit}
Let $A_b,A_c$ be real-analytic Abel functions for $\E_b,\E_c$ respectively.
If $A_c(x)-A_b(x)$ has a limit in $\R\cup\{-\infty,+\infty\}$ as $x\to \infty$, then $b = c$ and $A_c-A_b \in \R$.
\end{theorem}

\begin{proof}
Put $D\coloneqq A_c-A_b$.
Choose $R>1$ large enough that $A_b$ and $A_c$ are defined on $(R-1,\infty)$, $\E_b(x),\E_c(x)>x+1$, and $e^x\geq 1+|b-c|$ for $x\geq R$.
Then
\[
\E_b(x+1) \geq 2e^x-b\geq e^x+1+|b-c|-b\geq \E_c(x)+1
\]
and likewise $\E_c(x+1)\geq \E_b(x)+1$.
We claim that for each $n$, we have
\[
\E_b^{\circ n}(x-1)+1\leq \E_c^{\circ n}(x)
\leq \E_b^{\circ n}(x+1)-1\quad \text{for all }x\geq R+1.
\]
Indeed, these are equalities for $n=0$, and if the claim holds for $n$, then
\[
\E_b^{\circ(n+1)}(x-1)+1 = \E_b^{\circ n}(\E_b(x-1))+1\leq \E_c^{\circ n}(\E_b(x-1)+1) \leq \E_c^{\circ (n+1)}(x)
\]
and likewise $\E_b^{\circ(n+1)}(x+1)-1\geq \E_c^{\circ (n+1)}(x)$.
Then $A_b(x-1)<A_b(\E_c^{\circ n}(x))-n<A_b(x+1)$, so
\begin{equation}\label{eq:bounds}
A_c(x)-A_b(x+1) \leq D(\E_c^{\circ n}(x)) \leq A_c(x)-A_b(x-1).
\end{equation}
Suppose that $D$ has a limit in $\R\cup\{-\infty,+\infty\}$ as $x\to \infty$.
Fixing $x = x_0 \geq R+1$ and taking $n\to \infty$ in~\eqref{eq:bounds} above, we see that this limit must belong to $\R$, as it lies between the real constants $A_c(x_0)-A_b(x_0+1)$ and $A_c(x_0)-A_b(x_0-1)$.
Let $\lambda\coloneqq \lim\limits_{t\to \infty}D(t)$.
Letting $n\to\infty$ in~\eqref{eq:bounds} and rearranging gives
\[
A_b(x-1)\leq A_c(x)-\lambda \leq A_b(x+1)\quad\text{for all }x\geq R+1.
\]
As $A_b$ is analytic with $A_b'>0$, the function $h\coloneqq A_b^{\operatorname{inv}}\circ(A_c-\lambda)$ is defined and analytic on a neighborhood of $[R+1,\infty)$ and $|h(x)-x|\leq 1$.
Using the Abel equation, we compute
\[
A_b \circ h \circ \E_c = A_c\circ \E_c-\lambda = A_c+1-\lambda = A_b\circ h+1 = A_b \circ \E_b\circ h,
\]
so $h\circ \E_c = \E_b \circ h$ by injectivity of $A_b$.
Thus Proposition~\ref{prop:nonconj} applies and gives $b = c$.
Since $b=c$, the Abel equations give $D(\E_c(x))=D(x)$ for all $x$ in the domain of $D$, so $D(x)=D(\E_c^{\circ n}(x))\to\lambda$ as $n\to\infty$ and $D$ is identically equal to $\lambda$.
\end{proof}

Using that elements of Hardy fields are eventually monotone and that the germs at $+\infty$ of unary functions definable in an o-minimal expansion of the real field form a Hardy field, we have the following.

\begin{corollary}\label{cor:not-ominimal}
Let $A_b,A_c$ be real-analytic Abel functions for $\E_b,\E_c$ respectively.
If the germs of $A_b$ and $A_c$ at $+\infty$ belong to a common Hardy field, then $b=c$ and $A_c-A_b\in\R$.
In particular, if restrictions of both $A_b$ and $A_c$ to some half-line $(R,\infty)$ are definable in a common o-minimal expansion of the real field, then $b = c$ and $A_c -A_b \in \R$.
\end{corollary}

\begin{remark}
Theorem~\ref{thm:main} and Corollary~\ref{cor:not-ominimal} provide many o-minimal expansions of the real field that cannot be amalgamated into a common o-minimal expansion, so this gives another proof that there is no largest o-minimal expansion, a result first shown in~\cite{RSW03}.
These results also show that adjoining Abel functions is quite a bit more delicate than adjoining the exponential function.
Indeed, the exponential function can always be adjoined without destroying o-minimality~\cite{Speissegger} and is always present as soon as there is some definable function exceeding every polynomial~\cite{Miller}, but this is very much \emph{not} true for Abel functions.
\end{remark}

\section*{AI methodology}

The original 114-page proof of o-minimality for the tail of a particular Abel function constructed using Szekeres' theorem in the case $c=1$ was found by the authors using ChatGPT~6 Astra on September~6, 2026.
That proof used the algebra of functions needed for the double induction on the number of unbounded coordinates and exponential terms, together with a sequential variant of the dichotomy for logarithmically separated versus non-separated regular zeros, but had a very different structure from the proof presented here.
The authors largely reworked the argument and extended it to the family of Abel equations for $x\mapsto e^x-c$, in collaboration with ChatGPT~6 and Claude Opus~5.5.

The original proof split sequences of regular zeros into two cases according to whether, within certain groups of unbounded coordinates, the differences $A(s_i)-A(s_j)$ stay sufficiently far from the integers.
The case when these differences are far from the integers was handled by long ad hoc lower bounds for polynomial ideals evaluated along the sequence of zeros.
In the other case, two coordinates were merged after iterating $L$ a number of times depending on these bounds.

The present proof is substantially simplified by working with a single nonstandard regular zero in an ultrapower rather than with a sequence of regular zeros.
Now, the only case distinction is between logarithmically separated and non-separated regular zeros, with no condition modulo the integers.
The separated case uses growth estimates for $A$ and Hardy-field approximations of iterated logarithms, and concludes with a contradiction between two bounds on definable-closure rank in the polynomially bounded o-minimal structure $\R_{\an}$.
In the non-separated case, we still iterate $L$ and merge two unbounded coordinates, but through exact changes of variables that preserve regularity.

A version of the original proof was formalized in Lean~4 down to Mathlib using ChatGPT~5.6 and~6 by September~20, 2026 \cite{LeanFormalization}.

\section*{Acknowledgements}

We thank Lou van den Dries and Sergei Starchenko for helpful comments.

Chernikov was partially supported by the NSF Research Grants DMS-2246598 and DMS-2554164, and by the Alexander von Humboldt Foundation.

\begingroup\small
\bibliographystyle{abbrv}
\bibliography{transexp}

@preamble{ {\providecommand{\noopsort}[1]{}} }

@book{ADHBook,
  author    = {Aschenbrenner, Matthias and {\noopsort{Dries}}{van den Dries}, Lou and {\noopsort{Hoeven}}{van der Hoeven}, Joris},
  title     = {Asymptotic Differential Algebra and Model Theory of Transseries},
  series    = {Annals of Mathematics Studies},
  volume    = {195},
  publisher = {Princeton University Press},
  address   = {Princeton, NJ},
  year      = {2017},
  doi       = {10.1515/9781400885411},
  url       = {https://doi.org/10.1515/9781400885411}
}

@article{ADHHardy,
  author  = {Aschenbrenner, Matthias and {\noopsort{Dries}}{van den Dries}, Lou and {\noopsort{Hoeven}}{van der Hoeven}, Joris},
  title   = {Constructing {$\upo$}-free {H}ardy fields},
  journal = {J. Anal. Math.},
  volume  = {159},
  year    = {2026},
  pages   = {513--579},
  doi     = {10.1007/s11854-026-0447-y},
  url     = {https://doi.org/10.1007/s11854-026-0447-y}
}

@article{Ambrozy,
  author  = {Ambro\.{z}y, Zofia},
  title   = {A note on a theorem of {L}ion},
  journal = {Bull. Polish Acad. Sci. Math.},
  volume  = {61},
  number  = {1},
  year    = {2013},
  pages   = {1--7},
  doi     = {10.4064/ba61-1-1},
  url     = {https://doi.org/10.4064/ba61-1-1}
}

@article{BelitskiiLyubich,
  author  = {Belitskii, Genrich and Lyubich, Yuri},
  title   = {The real-analytic solutions of the {A}bel functional equation},
  journal = {Studia Math.},
  volume  = {134},
  number  = {2},
  year    = {1999},
  pages   = {135--141},
  doi     = {10.4064/sm-134-2-135-141},
  url     = {https://doi.org/10.4064/sm-134-2-135-141}
}

@article{BonetDomanski,
  author  = {Bonet, Jos\'e and Doma\'nski, Pawe{\l}},
  title   = {Abel's functional equation and eigenvalues of composition operators on spaces of real analytic functions},
  journal = {Integral Equations Operator Theory},
  volume  = {81},
  number  = {4},
  year    = {2015},
  pages   = {455--482},
  doi     = {10.1007/s00020-014-2175-4},
  url     = {https://doi.org/10.1007/s00020-014-2175-4}
}

@article{Boshernitzan1981,
  author  = {Boshernitzan, Michael},
  title   = {An extension of {H}ardy's class {$L$} of ``orders of infinity''},
  journal = {J. Analyse Math.},
  volume  = {39},
  year    = {1981},
  pages   = {235--255},
  doi     = {10.1007/BF02803337},
  url     = {https://doi.org/10.1007/BF02803337}
}

@article{Boshernitzan1986,
  author  = {Boshernitzan, Michael},
  title   = {Hardy fields and existence of transexponential functions},
  journal = {Aequationes Math.},
  volume  = {30},
  year    = {1986},
  pages   = {258--280},
  doi     = {10.1007/BF02189932},
  url     = {https://doi.org/10.1007/BF02189932}
}

@book{Bourbaki,
  author    = {Bourbaki, Nicolas},
  title     = {Fonctions d'une variable r\'eelle: {T}h\'eorie \'el\'ementaire},
  series    = {\'El\'ements de math\'ematique},
  publisher = {Hermann},
  address   = {Paris},
  year      = {1976}
}

@book{Conway,
  author    = {Conway, John B.},
  title     = {Functions of One Complex Variable {I}},
  edition   = {Second},
  series    = {Graduate Texts in Mathematics},
  volume    = {11},
  publisher = {Springer-Verlag},
  address   = {New York-Berlin},
  year      = {1978},
  doi       = {10.1007/978-1-4612-6313-5},
  url       = {https://doi.org/10.1007/978-1-4612-6313-5}
}

@article{deBoor,
  author  = {{\noopsort{Boor}}{de Boor}, Carl},
  title   = {Divided differences},
  journal = {Surv. Approx. Theory},
  volume  = {1},
  year    = {2005},
  pages   = {46--69},
  eprint  = {math/0502036},
  url     = {https://arxiv.org/abs/math/0502036}
}

@incollection{DriesSurvey,
  author    = {{\noopsort{Dries}}{van den Dries}, Lou},
  title     = {O-minimal structures and real analytic geometry},
  booktitle = {Current Developments in Mathematics, 1998},
  publisher = {International Press},
  address   = {Somerville, MA},
  year      = {1999},
  pages     = {105--152},
  url       = {https://archive.intlpress.com/site/pub/files/_fulltext/journals/cdm/1998/1998/0001/CDM-1998-1998-0001-a004.pdf}
}

@article{DMM,
  author  = {{\noopsort{Dries}}{van den Dries}, Lou and Macintyre, Angus and Marker, David},
  title   = {The elementary theory of restricted analytic fields with exponentiation},
  journal = {Ann. of Math. (2)},
  volume  = {140},
  number  = {1},
  year    = {1994},
  pages   = {183--205},
  doi     = {10.2307/2118545},
  url     = {https://doi.org/10.2307/2118545}
}

@book{GuilleminPollack,
  author    = {Guillemin, Victor and Pollack, Alan},
  title     = {Differential Topology},
  publisher = {Prentice-Hall},
  address   = {Englewood Cliffs, NJ},
  year      = {1974},
  url       = {https://web.math.ucsb.edu/~bigelow/books/guillemin_pollack.pdf}
}

@article{KarpinskiMacintyre,
  author  = {Karpinski, Marek and Macintyre, Angus},
  title   = {A generalization of {W}ilkie's theorem of the complement, and an application to {P}faffian closure},
  journal = {Selecta Math. (N.S.)},
  volume  = {5},
  number  = {4},
  year    = {1999},
  pages   = {507--516},
  doi     = {10.1007/s000290050055},
  url     = {https://doi.org/10.1007/s000290050055}
}

@book{Khovanskii,
  author    = {Khovanski\u{\i}, A. G.},
  title     = {Fewnomials},
  series    = {Translations of Mathematical Monographs},
  volume    = {88},
  publisher = {American Mathematical Society},
  address   = {Providence, RI},
  year      = {1991},
  doi       = {10.1090/mmono/088},
  url       = {https://doi.org/10.1090/mmono/088}
}

@article{Lion,
  author  = {Lion, Jean-Marie},
  title   = {Finitude simple et structures o-minimales},
  journal = {J. Symbolic Logic},
  volume  = {67},
  number  = {4},
  year    = {2002},
  pages   = {1616--1622},
  doi     = {10.2178/jsl/1190150303},
  url     = {https://doi.org/10.2178/jsl/1190150303}
}

@article{Miller,
  author  = {Miller, Chris},
  title   = {Exponentiation is hard to avoid},
  journal = {Proc. Amer. Math. Soc.},
  volume  = {122},
  number  = {1},
  year    = {1994},
  pages   = {257--259},
  doi     = {10.2307/2160869},
  url     = {https://doi.org/10.2307/2160869}
}

@book{MilnorTopology,
  author    = {Milnor, John W.},
  title     = {Topology from the Differentiable Viewpoint},
  publisher = {The University Press of Virginia},
  address   = {Charlottesville, VA},
  year      = {1965},
  url       = {https://math.uchicago.edu/~may/REU2017/MilnorDiff.pdf}
}

@misc{Padgett2022,
  author        = {Padgett, Adele},
  title         = {Sublogarithmic-transexponential series},
  year          = {2022},
  note          = {Preprint, arXiv:2211.06736},
  eprint        = {2211.06736},
  archivePrefix = {arXiv},
  url           = {https://arxiv.org/abs/2211.06736}
}

@article{Szekeres,
  author  = {Szekeres, George},
  title   = {Fractional iteration of exponentially growing functions},
  journal = {J. Austral. Math. Soc.},
  volume  = {2},
  number  = {3},
  year    = {1962},
  pages   = {301--320},
  doi     = {10.1017/S1446788700026902},
  url     = {https://doi.org/10.1017/S1446788700026902}
}

@article{Wilkie,
  author  = {Wilkie, A. J.},
  title   = {A theorem of the complement and some new o-minimal structures},
  journal = {Selecta Math. (N.S.)},
  volume  = {5},
  number  = {4},
  year    = {1999},
  pages   = {397--421},
  doi     = {10.1007/s000290050052},
  url     = {https://doi.org/10.1007/s000290050052}
}

@article{Kneser,
  author  = {Kneser, Hellmuth},
  title   = {Reelle analytische {L}\"{o}sungen der {G}leichung {$\varphi(\varphi(x))=e^x$} und verwandter {F}unktional\-gleichungen},
  journal = {J. Reine Angew. Math.},
  fjournal = {Journal f\"{u}r die Reine und Angewandte Mathematik. [Crelle's Journal]},
  volume  = {187},
  year    = {1950},
  pages   = {56--67},
  doi     = {10.1515/crll.1950.187.56},
  url     = {https://doi.org/10.1515/crll.1950.187.56}
}

@article{DriesMiller,
  author  = {{\noopsort{Dries}}{van den Dries}, Lou and Miller, Chris},
  title   = {On the real exponential field with restricted analytic functions},
  journal = {Israel J. Math.},
  volume  = {85},
  number  = {1-3},
  year    = {1994},
  pages   = {19--56},
  doi     = {10.1007/BF02758635},
  url     = {https://doi.org/10.1007/BF02758635}
}

@article {PS86,
	author = {Pillay, Anand and Steinhorn, Charles},
	fjournal = {Transactions of the American Mathematical Society},
	journal = {Trans. Amer. Math. Soc.},
	number = {2},
	pages = {565--592},
	title = {Definable sets in ordered structures. {I}},
	volume = {295},
	year = {1986},
	doi = {10.2307/2000052},
	url = {https://doi.org/10.2307/2000052}}

@article {vdD97,
	author = {{\noopsort{Dries}}{van den Dries}, Lou},
	fjournal = {Journal of Symbolic Logic},
	journal = {J. Symbolic Logic},
	pages = {14--34},
	title = {${T}$-Convexity and Tame Extensions {II}},
	volume = {62},
	year = {1997},
	doi = {10.2307/2275729},
	url = {https://doi.org/10.2307/2275729}}

@article {vdD86,
	author = {{\noopsort{Dries}}{van den Dries}, Lou},
	fjournal = {Bulletin of the American Mathematical Society},
	journal = {Bull. Amer. Math. Soc. (N.S.)},
	pages = {189--193},
	title = {A generalization of the {T}arski-{S}eidenberg theorem, and some nondefinability results},
	volume = {15},
	year = {1986},
	doi = {10.1090/S0273-0979-1986-15468-6},
	url = {https://doi.org/10.1090/S0273-0979-1986-15468-6}}

@book {vdDbook,
	author = {{\noopsort{Dries}}{van den Dries}, Lou},
	publisher = {Cambridge University Press},
	series = {London Mathematical Society Lecture Note Series},
	title = {Tame Topology and o-Minimal Structures},
	volume = {248},
	year = {1998},
	doi = {10.1017/CBO9780511525919},
	url = {https://doi.org/10.1017/CBO9780511525919}}

@article {Mil94B,
	author = {Miller, Chris},
	title = {Expansions of the real field with power functions},
	journal = {Ann. Pure Appl. Logic},
	fjournal = {Annals of Pure and Applied Logic},
	volume = {68},
	year = {1994},
	number = {1},
	pages = {79--94},
	doi = {10.1016/0168-0072(94)90048-5},
	url = {https://doi.org/10.1016/0168-0072(94)90048-5}}

@article{Sjoden,
  author   = {Sj\"{o}din, Gunnar},
  title    = {Hardy-fields},
  journal  = {Ark. Mat.},
  fjournal = {Arkiv f\"{o}r Matematik},
  volume   = {8},
  number   = {3},
  year     = {1971},
  pages    = {217--237},
  doi      = {10.1007/BF02589574},
  url      = {https://doi.org/10.1007/BF02589574}
}

@article{RSW03,
  author  = {Rolin, Jean-Philippe and Speissegger, Patrick and Wilkie, A. J.},
  title   = {Quasianalytic {D}enjoy-{C}arleman classes and o-minimality},
  journal = {J. Amer. Math. Soc.},
  volume  = {16},
  number  = {4},
  year    = {2003},
  pages   = {751--777},
  doi     = {10.1090/S0894-0347-03-00427-2},
  url     = {https://doi.org/10.1090/S0894-0347-03-00427-2}
}

@article{Speissegger,
  author  = {Speissegger, Patrick},
  title   = {The {P}faffian closure of an o-minimal structure},
  journal = {J. Reine Angew. Math.},
  volume  = {508},
  year    = {1999},
  pages   = {189--211},
  doi     = {10.1515/crll.1999.508.189},
  url     = {https://doi.org/10.1515/crll.1999.508.189}
}

@misc{ADHMaximal2024,
  author        = {Aschenbrenner, Matthias and {\noopsort{Dries}}{van den Dries}, Lou and {\noopsort{Hoeven}}{van der Hoeven}, Joris},
  title         = {The theory of maximal {H}ardy fields},
  year          = {2024},
  note          = {Preprint, arXiv:2408.05232},
  eprint        = {2408.05232},
  archivePrefix = {arXiv},
  url           = {https://arxiv.org/abs/2408.05232}
}

@misc{BvdH2023,
  author        = {Bagayoko, Vincent and {\noopsort{Hoeven}}{van der Hoeven}, Joris},
  title         = {The hyperserial field of surreal numbers},
  year          = {2023},
  note          = {Preprint, arXiv:2310.14873},
  eprint        = {2310.14873},
  archivePrefix = {arXiv},
  url           = {https://arxiv.org/abs/2310.14873}
}

@misc{BvdHK2021,
  author        = {Bagayoko, Vincent and {\noopsort{Hoeven}}{van der Hoeven}, Joris and Kaplan, Elliot},
  title         = {Hyperserial fields},
  year          = {2021},
  note          = {Preprint, HAL:hal-03196388},
  eprint        = {hal-03196388},
  archivePrefix = {HAL},
  url           = {https://hal.science/hal-03196388}
}

@article{vdDvdHK2019,
  author  = {{\noopsort{Dries}}{van den Dries}, Lou and {\noopsort{Hoeven}}{van der Hoeven}, Joris and Kaplan, Elliot},
  title   = {Logarithmic hyperseries},
  journal = {Trans. Amer. Math. Soc.},
  volume  = {372},
  number  = {7},
  year    = {2019},
  pages   = {5199--5241},
  doi     = {10.1090/tran/7876},
  url     = {https://doi.org/10.1090/tran/7876}
}

@article{LEseries,
  author  = {{\noopsort{Dries}}{van den Dries}, Lou and Macintyre, Angus and Marker, David},
  title   = {Logarithmic-exponential series},
  journal = {Ann. Pure Appl. Logic},
  volume  = {111},
  number  = {1-2},
  year    = {2001},
  pages   = {61--113},
  doi     = {10.1016/S0168-0072(01)00035-5},
  url     = {https://doi.org/10.1016/S0168-0072(01)00035-5}
}

@article{DriesMillerGeometric,
  author  = {{\noopsort{Dries}}{van den Dries}, Lou and Miller, Chris},
  title   = {Geometric categories and o-minimal structures},
  journal = {Duke Math. J.},
  volume  = {84},
  number  = {2},
  year    = {1996},
  pages   = {497--540},
  doi     = {10.1215/S0012-7094-96-08416-1},
  url     = {https://doi.org/10.1215/S0012-7094-96-08416-1}
}

@article{DriesSpeisseggerMultisummable,
  author  = {{\noopsort{Dries}}{van den Dries}, Lou and Speissegger, Patrick},
  title   = {The field of reals with multisummable series and the exponential function},
  journal = {Proc. London Math. Soc. (3)},
  volume  = {81},
  number  = {3},
  year    = {2000},
  pages   = {513--565},
  doi     = {10.1112/S0024611500012648},
  url     = {https://doi.org/10.1112/S0024611500012648}
}

@misc{Fu2026,
  author        = {Fu, Yayi},
  title         = {Towards trans-exponential o-minimal expansion of {$(\mathbb{R},+,\cdot,0,1,<)$}},
  year          = {2026},
  note          = {Preprint, arXiv:2604.03477},
  eprint        = {2604.03477},
  archivePrefix = {arXiv},
  url           = {https://arxiv.org/abs/2604.03477}
}

@article{LionMillerSpeissegger,
  author  = {Lion, Jean-Marie and Miller, Chris and Speissegger, Patrick},
  title   = {Differential equations over polynomially bounded o-minimal structures},
  journal = {Proc. Amer. Math. Soc.},
  volume  = {131},
  number  = {1},
  year    = {2003},
  pages   = {175--183},
  doi     = {10.1090/S0002-9939-02-06509-7},
  url     = {https://doi.org/10.1090/S0002-9939-02-06509-7}
}

@article{MarkerMillerLevels,
  author  = {Marker, David and Miller, Chris},
  title   = {Levelled o-minimal structures},
  journal = {Rev. Mat. Univ. Complut. Madrid},
  volume  = {10},
  number  = {Special Issue, suppl.},
  year    = {1997},
  pages   = {241--249},
  doi     = {10.5209/rev_REMA.1997.v10.17371},
  url     = {https://doi.org/10.5209/rev_REMA.1997.v10.17371}
}

@article{MillerSpeisseggerPfaffian,
  author  = {Miller, Chris and Speissegger, Patrick},
  title   = {{P}faffian differential equations over exponential o-minimal structures},
  journal = {J. Symbolic Logic},
  volume  = {67},
  number  = {1},
  year    = {2002},
  pages   = {438--448},
  doi     = {10.2178/jsl/1190150053},
  url     = {https://doi.org/10.2178/jsl/1190150053}
}

@misc{LeanFormalization,
  author       = {Chernikov, Artem and Kaplan, Elliot and Padgett, Adele},
  title        = {A {Lean} Formalization of a transexponential o-minimal structure},
  year         = {2026},
  howpublished = {\url{https://github.com/archernikov/abel-formalization}},
  note         = {Lean 4 formalization, GitHub repository}
}

@misc{Millernote,
  author  = {Miller, Chris},
  title   = {Re-examination of an old question},
  year    = {2023},
  note    = {Unpublished note, version of February 7, 2023, \url{https://people.math.osu.edu/miller.1987/qpole.pdf}},
  url     = {https://people.math.osu.edu/miller.1987/qpole.pdf}
}

@article{Milnor64,
  author  = {Milnor, John W.},
  title   = {On the {B}etti numbers of real varieties},
  journal = {Proc. Amer. Math. Soc.},
  volume  = {15},
  year    = {1964},
  pages   = {275--280},
  doi     = {10.1090/S0002-9939-1964-0161339-9},
  url     = {https://doi.org/10.1090/S0002-9939-1964-0161339-9}
}

@article{RS2015,
  author  = {Rolin, Jean-Philippe and Servi, Tamara},
  title   = {Quantifier elimination and rectilinearization theorem for generalized quasianalytic algebras},
  journal = {Proc. London Math. Soc. (3)},
  volume  = {110},
  number  = {5},
  year    = {2015},
  pages   = {1207--1247},
  doi     = {10.1112/plms/pdv010},
  url     = {https://doi.org/10.1112/plms/pdv010}
}

@phdthesis{Schmeling2001,
  author  = {Schmeling, Michael},
  title   = {Corps de transs\'{e}ries},
  school  = {Universit\'{e} Paris VII},
  year    = {2001}
}

@article{Wilkie1996,
  author  = {Wilkie, A. J.},
  title   = {Model completeness results for expansions of the ordered field of real numbers by restricted {P}faffian functions and the exponential function},
  journal = {J. Amer. Math. Soc.},
  volume  = {9},
  number  = {4},
  year    = {1996},
  pages   = {1051--1094},
  doi     = {10.1090/S0894-0347-96-00216-0},
  url     = {https://doi.org/10.1090/S0894-0347-96-00216-0}
}

@article {Gab68,
	author = {Gabrielov, Andrei},
	title = {Projections of semianalytic sets},
	journal = {Funct. Anal. Appl.},
	volume = {2},
	year = {1968},
	number = {4},
	pages = {282--291},
	doi = {10.1007/BF01075680},
	url = {https://doi.org/10.1007/BF01075680}}

\endgroup

\end{document}